\newif\ifCJM
\CJMtrue
\IfFileExists{CUP-JNL-CJM.cls}{}{\CJMfalse}
\IfFileExists{crimson.sty}{}{\CJMfalse}
\IfFileExists{etoc.sty}{}{\CJMfalse}
\IfFileExists{newtxmath.sty}{}{\CJMfalse}
\ifCJM
  \documentclass[oupthm,nocrop,noinfo]{CUP-JNL-CJM}
\else
  \documentclass[11pt]{article}
  \usepackage[margin=28mm]{geometry}
\fi
\usepackage{amsmath,amsthm,amscd,amssymb,mathrsfs,graphicx,amsfonts,mathrsfs}
\usepackage{amsfonts}
\usepackage{amssymb,enumerate}
\usepackage{amsthm}
\usepackage[all]{xy}
\usepackage{amsmath,amssymb,amsthm,mathtools}
\usepackage{graphicx,etoolbox}
\usepackage[numbers,sort&compress]{natbib}
\ifCJM\theoremstyle{oupplain}\else\theoremstyle{plain}\fi
\newtheorem{theorem}{Theorem}[section]
\newtheorem{mainthm}[theorem]{Theorem}

\newtheorem{proposition}[theorem]{Proposition}
\newtheorem{lemma}[theorem]{Lemma}
\newtheorem{corollary}[theorem]{Corollary}
\ifCJM\theoremstyle{oupdefinition}\else\theoremstyle{definition}\fi
\newtheorem{example}[theorem]{Example}
\ifCJM\theoremstyle{oupremark}\else\theoremstyle{remark}\fi

\numberwithin{equation}{section}

\DeclareMathOperator{\cd}{cd}
\DeclareMathOperator{\depthop}{depth}
\DeclareMathOperator{\Spec}{Spec}
\DeclareMathOperator{\htop}{ht}
\DeclareMathOperator{\pd}{pd}
\DeclareMathOperator{\Hom}{Hom}
\DeclareMathOperator{\Ext}{Ext}
\DeclareMathOperator{\Tor}{Tor}
\newcommand{\m}{\mathfrak m}

\newcommand{\p}{\mathfrak p}
\newcommand{\R}{\mathbf R}
\newcommand{\F}{\mathbb F}
\newcommand{\LL}{\mathcal L}
\newcommand{\DD}{\mathcal D}
\allowdisplaybreaks[2]
\ifCJM\articletype{RESEARCH ARTICLE}
\jname{}
\jyear{2026}
\makeatletter
\newenvironment{proof}[1][\proofname]{%
 \par\pushQED{\qed}\normalfont
 \topsep6\p@\@plus6\p@\relax
 \trivlist\item[\hskip\labelsep\itshape #1\@addpunct{.}]\ignorespaces
}{\popQED\endtrivlist\@endpefalse}
\let\ps@titlepage\ps@empty
\apptocmd{\ps@headings}{\let\@oddfoot\@empty\let\@evenfoot\@empty}{}{}
\makeatother
\else\usepackage{hyperref}\fi\hypersetup{hidelinks,pdftitle={Depth-three vanishing in ramified mixed characteristic},pdfauthor={Guocheng Dai and Xiaoyan Yang}}
\begin{document}
\ifCJM\pagestyle{headings}
\setlength{\headheight}{10pt}
\raggedbottom
\begin{Frontmatter}
\title[Depth-three vanishing in ramified mixed characteristic]{Depth-three vanishing in\\ramified mixed characteristic}
\author{Guocheng Dai}
\author{Xiaoyan Yang}
\authormark{G. Dai and X. Yang}
\else
\title{Depth-three vanishing in ramified mixed characteristic}
\author{Guocheng Dai, Xiaoyan Yang}
\date{}
\maketitle
\raggedbottom
\fi
\def\PaperAbstract{Let \((R,\m)\) be a \(d\)-dimensional regular local
ring of mixed characteristic \((0,p)\), and let \(I\subsetneq R\) be an ideal.
We prove that \(\depthop(R/I)\ge3\) implies \(\cd(I,R)\le d-3\),
thereby answering Ma's question in the ramified case.
After a faithfully flat base change it suffices to study the Matlis dual
\(N\) of \(\mathrm{H}_I^{d-2}(R)\), working modulo each prime factor of \(p\).
Frobenius pullbacks over a regular ring of characteristic \(p\),
together with descent along integral extensions, reduce the problem
to finitely many Artin--Schreier classes.
Comparing sections on Taylor thickenings then yields an embedding
\(N\hookrightarrow R^b\).
The image is \(p\)-saturated and stable under derivations, so it is
a direct summand of \(R^b\). Its inclusion in \(\m R^b\) forces it to vanish.}
\ifCJM
\abstract{\PaperAbstract}
\end{Frontmatter}
\else
\begin{abstract}\PaperAbstract\end{abstract}
\fi

\section{Introduction}
For a Noetherian local ring \(R\), an ideal \(I\subset R\) and an
integer \(n\), Grothendieck \cite[p.~79]{Hartshorne} asked for conditions
under which \(\mathrm{H}^i_I(M)\) vanishes for all \(i>n\) and all
\(R\)-modules \(M\). The case \(n=\dim R\) is Grothendieck's vanishing
theorem.

Throughout, let \((R,\m)\) be a \(d\)-dimensional regular local ring
of mixed characteristic \((0,p)\), \(I\subsetneq R\) an ideal, and
\(A=R/I\). The local cohomological dimension of \(I\) is
\[
 \cd(I,R)=\sup\{j:\mathrm{H}^j_I(R)\ne0\},
 \quad \sup\varnothing=-\infty .
\]
If \(\depthop A\ge1\), then \(\dim A\ge1\), so Hartshorne--Lichtenbaum
vanishing \cite[Theorem~3.1]{HartshorneVan} gives \(\cd(I,R)\le d-1\).
If \(\depthop A\ge2\), Hartshorne's connectedness theorem
\cite[Theorem~2.2]{HartshorneConn} shows that the punctured spectrum
is connected, and it stays connected after completion, strict
henselization and a further completion.
The second vanishing theorem then gives \(\cd(I,R)\le d-2\), by
Zhang \cite[Theorem~1.4]{ZhangSVT} in the unramified case and
Scheffelin \cite[Theorem~1.3]{Scheffelin} in the ramified case.
These results serve only to record the depth-two bound in both
cases.

In characteristic \(p\), Peskine and Szpiro
\cite[Chap.~III, Section~4]{PSDepth}
proved the stronger bound \(\cd(I,R)\le d-\depthop A\).
In characteristic zero this bound can fail when the depth is at
least four, even for determinantal ideals \cite[Example~2.6]{Varbaro}. The depth-three
bound nevertheless holds for regular local rings essentially of finite
type over a field of characteristic zero by \cite[Corollary~2.8]{DaoTakagi}.
In mixed characteristic, Ma \cite[Theorem~3(i)]{MaDepth} proved
the following bound when \(R\) is unramified (\(p\notin\m^2\))
and asked whether it extends to the ramified case (\(p\in\m^2\))
\cite[p.~5, final question]{MaDepth}. We answer Ma's question
affirmatively.
\begin{mainthm}\label{thm:main}
Let \((R,\m)\) be a \(d\)-dimensional regular local ring of mixed
characteristic \((0,p)\), let \(I\subsetneq R\) be an ideal, and put
\(A=R/I\). If \(\depthop A\geq3\), then \(\cd(I,R)\le d-3\).
\end{mainthm}

The bound is sharp when \(A\) is Cohen--Macaulay of dimension three
and \(\htop I>0\): then \(\htop I=d-3\) and
\(\mathrm{H}_I^{d-3}(R)\ne0\).
No regularity assumption on \(p\) in \(A\) is needed.
In Example~\ref{ex:two-components}, \(p\) vanishes on one component
of \(A\) and is regular on the other.

In the unramified case \(R/pR\) is regular, so Frobenius is flat.
In the ramified case a reduced component of \(R/pR\) may be
singular, so Frobenius need not be flat by Kunz's theorem
\cite[Tag~0EC0]{Stacks}.

Lemma~\ref{lem:torsion} reduces Theorem~\ref{thm:main} to the
vanishing of \(M=\mathrm{H}_I^{d-2}(R)\). Although \(pM=M\) and
every element of \(M\) is killed by a power of \(p\), these
properties alone do not imply \(M=0\). After the faithfully
flat reduction of Section~\ref{sec:formal}, we study the Matlis dual
\[
 N=\mathbb{D}_R(M)\cong\varprojlim_n\mathrm{H}^2_\m(R/I^n).
\]
Since \(\mathrm{H}^2_\m(A)=0\), every class in \(N\) has zero first
coordinate. To show that all higher coordinates vanish, we construct
an \(R\)-linear map \(\Psi:N\to R^b\), for some integer \(b\),
commuting with derivations over the coefficient ring and satisfying
\[
 \Psi(N)\subseteq\m R^b,\quad
 \Psi\bmod u:N/uN\hookrightarrow (R/uR)^b
 \quad\text{for every prime factor }u\mid p.
\]
By Lemma~\ref{lem:prime-reduction}, \(\Psi\) is then injective
with \(p\)-saturated image, even when \(p\) has repeated factors.
Together with stability under derivations, \(p\)-saturation makes
the image a direct summand (Section~\ref{sec:finish}).
Its inclusion in \(\m R^b\) then forces it to vanish.

For each \(u\), write \(C=R/uR=B/(\gamma)\) with \(B\) regular
of characteristic \(p\). We take Frobenius pullbacks over \(B\)
before imposing \(\gamma\). Comparing \(A/uA\) with a two-term
complex of integral extensions leads to the exact sequence
\eqref{eq:cone}. Two comparison kernels enter the proof.
In degree three, injectivity of \(\gamma\) on the Frobenius limit
of the kernel removes the obstruction to lifting classes from \(N/uN\). Descent then allows lifts in the Frobenius limit of the degree-two kernel.

The Frobenius images of this kernel eventually span a module of
finite length. Thus finitely many Artin--Schreier torsors suffice
to describe the classes modulo \(u\) (Theorem~\ref{thm:fixed}).
Differences of sections on Taylor thickenings give the linear forms
defining \(\Psi\). Modulo \(u\), they recover the coefficients of
these classes. The zero first coordinate forces the coefficients
into the maximal ideal of \(C\).

Structure of the paper. Section~\ref{sec:formal} reduces the problem to formal local cohomology.
Sections~\ref{sec:taylor}--\ref{sec:curves} provide the tools for lifting
(Section~\ref{sec:comparison}), division by \(\gamma\)
(Section~\ref{sec:integral-bound}), and descent
(Section~\ref{sec:generic-descent}).
Section~\ref{sec:fixed} identifies the Artin--Schreier classes.
Section~\ref{sec:detection} constructs \(\Psi\) by recovering their
coefficients, and Section~\ref{sec:finish} proves Theorem~\ref{thm:main}.

\section{Reduction to formal local cohomology}\label{sec:formal}

\begin{lemma}\label{lem:torsion}
If \(\depthop A\geq3\), then
\(\mathrm{H}_I^j(R)=0\) for all \(j>d-2\).
Moreover, multiplication by \(p\) on \(M=\mathrm{H}_I^{d-2}(R)\)
is surjective, and every element of \(M\) is killed by a power of \(p\).
\end{lemma}
\begin{proof}
For a prime \(\p\supseteq I\) not containing the prime \(p\), put \(h=\htop\p\).
By the Auslander--Buchsbaum formula \cite[Tag~090V]{Stacks}
and localization,
\[
 \depthop A_\p=h-\pd_{R_\p}A_\p\ge h-\pd_R A\ge h-d+3.
\]
If \(h=d-1\), then the depth remains at least two after completion,
strict henselization and a further completion
\cite[Tag~0337]{Stacks}.
The punctured spectrum is connected by \cite[Theorem~2.2]{HartshorneConn}.
Since \(p\) is invertible here, the second vanishing theorem applies
in its equicharacteristic zero form
\cite[Theorem~2.9]{HunekeLyubeznik}. If \(h=d-2\), then positive depth suffices by Hartshorne--Lichtenbaum
vanishing \cite[Theorem~3.1]{HartshorneVan}. At smaller heights use
dimension vanishing \cite[Tag~0DXC]{Stacks}.
Thus \(\mathrm{H}_I^j(R)[1/p]=0\) for \(j\ge d-2\).

To remove the inversion of \(p\), put \(C_0=R/pR\). We prove
\(\mathrm{H}_I^j(C_0)=0\) for
\(j>d-3\).
Choose a free resolution \(L_\bullet\) of \(A\) over \(R\) of
length \(s=\pd_R A\le d-3\), with \(L_0=R\). Reduce modulo \(p\)
and pull back by the \(e\)-th Frobenius of \(C_0\). Call the
result \(L(e)\). For \(q=p^e\) we have
\[
 \mathrm{H}_0(L(e))=C_0/(IC_0)^{[q]},
\]
where brackets denote the ideal generated by \(q\)-th powers.
Inverting any generator of \(I\) makes \(L_\bullet\) split
exact. It does the same for \(L(e)\), so all its homology is
supported on \(V(I)\).
Put \(Q_e=C_0/(IC_0)^{[q]}\) and let \(E^\bullet\) be an
injective resolution of \(C_0\). The factorization
\(C_0\to L(e)\to Q_e\) induces
\[
 \Hom_{C_0}(Q_e,E^\bullet)\longrightarrow
 \Hom_{C_0}(L(e),\Gamma_I E^\bullet)\longrightarrow
 \Gamma_I E^\bullet,
\]
since \(Q_e\) is \(I\)-torsion. The composite is evaluation at
\(1\), hence induces the canonical map to local cohomology.
To compute the middle term, note that \(\Gamma_I E^\bullet\)
represents \(\R\Gamma_I(C_0)\). In its \v{C}ech model, applying
\(\Hom_{C_0}(L(e),-)\) to each positive-degree term gives an
acyclic complex, since \(L(e)\) becomes split exact there.
Thus the canonical map factors as
\[
 \Ext^j_{C_0}(Q_e,C_0)\longrightarrow
 \mathrm{H}^j(\Hom_{C_0}(L(e),C_0))\longrightarrow
 \mathrm{H}_I^j(C_0).
\]
For \(j>s\) the middle term vanishes. Since the ideals
\((IC_0)^{[q]}\) are cofinal with the ordinary powers,
\(\mathrm{H}_I^j(C_0)=\varinjlim_e\Ext^j_{C_0}(Q_e,C_0)=0\)
in these degrees.

The sequence \(0\to R\xrightarrow{p}R\to C_0\to0\) now gives
\(pM=M\) and bijectivity of \(p\) on \(\mathrm{H}_I^j(R)\) for
\(j>d-2\). These modules are \(p\)-power torsion by the first
part, and \(p\) is injective on them. Hence \(p^mx=0\) implies
\(x=0\), and \(\mathrm{H}_I^j(R)=0\) for \(j>d-2\).
\end{proof}

For the rest of the proof of Theorem~\ref{thm:main}, assume that
\(\depthop A\ge3\). To prove \(M=0\), we may complete \(R\)
and make its residue field algebraically closed.
Indeed, after completion take a Cohen coefficient ring \(V_0\)
\cite[Tag~032A]{Stacks}.
Sending \(x_1,\ldots,x_d\) to a regular system of parameters
presents the complete ring as
\(V_0[[x_1,\ldots,x_d]]/(p-g)\). In the ramified case \(p\) lies
in the square of the parameter ideal, so
\(g\in(x_1,\ldots,x_d)^2\). In the unramified case choose \(p\)
as the last parameter and set \(g=x_d\). In both cases the
quotient by the displayed equation is already regular of
dimension \(d\), so its surjection onto the complete ring is
an isomorphism.
Lift the residue field inclusion into an algebraic closure \(k\)
to \(V_0\to W(k)\), successively modulo powers of \(p\) by formal
smoothness \cite[Tag~0329]{Stacks}. The map of power
series rings is flat by the local criterion
\cite[Tag~00MK]{Stacks}, applied to the regular sequence
\(p,x_1,\ldots,x_d\). Its base change is faithfully flat with field
closed fibre, so depth and dimension are preserved
\cite[Tags~0337 and~00ON]{Stacks}. Flat base change
commutes with the \v{C}ech complex computing local cohomology.
Hence
\[
 V=W(k),\quad S=V[[x_1,\ldots,x_d]],\quad
 f=p-g,\quad R=S/(f),\quad B=S/pS.
\]
We keep the notation \(R,I,A\) and \(M\) after this base change.

Write \(\mathbb{D}_R\) for Matlis duality
\cite[Proposition~47.7.8, Tag~08Z9]{Stacks}, and
we use the same symbol
over any complete Noetherian local ring with the base ring as
subscript, identify the two duals on modules over a quotient. Write \(Z[a]=\ker(a:Z\to Z)\).
By faithfulness of Matlis duality, \(M=0\) if and only if
\(N=\mathbb{D}_R(M)=0\). The next lemma lets us test injectivity modulo
each prime factor of \(p\) separately.

\begin{lemma}\label{lem:prime-reduction}
Let \(\Psi:N\to R^b\) be \(R\)-linear. If
\(N/uN\to(R/uR)^b\) is injective for each prime factor \(u\) of
\(p\), then \(\Psi\) is injective and its image \(L_0\) is
\(p\)-saturated, that is, \(L_0\cap pR^b=pL_0\).
\end{lemma}
\begin{proof}
If \(\Psi(n)=uw\), injectivity modulo \(u\) gives \(n=un'\).
Cancelling \(u\) yields \(w=\Psi(n')\). Thus \(R^b/L_0\)
has no \(u\)-torsion for any prime factor of \(p\), hence no
\(p\)-torsion. This proves saturation.

Taking \(w=0\) gives \(\ker\Psi=u\ker\Psi\). Iterating over
the prime factors with multiplicity yields
\[
 \ker\Psi=p\ker\Psi\subseteq\bigcap_{j\ge1}p^jN=0.
\]
Indeed, every functional in \(p^jN\) vanishes on \(M[p^j]\),
and \(M=\bigcup_j M[p^j]\) by Lemma~\ref{lem:torsion}.
\end{proof}

We compute cohomology with support in \(\m\) by the augmented
\v{C}ech complex on the \(x_i\), also for modules over non-Noetherian
\(R\)-algebras. For modules over \(B\) we use the same notation
for support in the ideal generated by the variables. For a bounded
complex we totalize the resulting double complex.

For an \(R\)-algebra \(L\) put \(U(L)=\Spec L\setminus V(\m L)\).
The \v{C}ech complex on the \(x_i\) gives
\(\mathrm{H}^1(U(L),\mathcal O)=\mathrm{H}^2_\m(L)\).
For \(n\ge1\), put \(A_n=R/I^n\). Local duality and the direct-limit description
of local cohomology give
\[
 N\cong\varprojlim_n \mathbb{D}_R(\Ext_R^{d-2}(A_n,R))
 \cong\varprojlim_n\mathrm{H}^2_\m(A_n)
 \cong\varprojlim_n\mathrm{H}^1(U(A_n),\mathcal O)
\]
as in \cite[Theorem~3.5]{SchenzelFormal}. The terms at each level
are Artinian. Thus the images stabilize, and inverse limits are
exact on these systems by \cite[Tag~0598]{Stacks}.

\begin{proposition}\label{prop:ordinary-coefficient-pro-system}
Let \(t\) be a nonzero nonunit of \(R\). Set
\[
 V_n(t)=\operatorname{im}\bigl(\mathrm{H}^2_\m(A_n)
                      \longrightarrow \mathrm{H}^2_\m(A_n/tA_n)\bigr).
\]
Reduction induces an isomorphism
\(N/tN\xrightarrow{\sim}\varprojlim_n V_n(t)\).
\end{proposition}

\begin{proof}
Put \(J_n=(I^n:t)\). Multiplication by \(t\) gives an exact sequence
\[
 0\longrightarrow R/J_n\xrightarrow{\,t\,}A_n
 \longrightarrow A_n/tA_n\longrightarrow0.
\]
By Artin--Rees \cite[Tag~00IN]{Stacks}, for some \(c\) and all \(n\ge1\),
\[
 tJ_{n+c}=I^{n+c}\cap tR\subseteq tI^n,\quad
 J_{n+c}\subseteq I^n\subseteq J_n,
\]
where we used that \(t\) is a nonzerodivisor. Thus the two filtrations
are cofinal. Applying local cohomology gives exact sequences
\[
 \mathrm{H}^2_\m(R/J_n)\xrightarrow{\,t\,}
 \mathrm{H}^2_\m(A_n)\longrightarrow V_n(t)\longrightarrow0.
\]
All terms are Artinian, so these sequences remain exact on passing
to inverse limits. By cofinality the first two limits identify with
\(N\). Since the composite \(A_n\to R/J_n\xrightarrow{t}A_n\)
is multiplication by \(t\), we obtain
\[
 N\xrightarrow{\,t\,}N\longrightarrow\varprojlim_n V_n(t)
 \longrightarrow0,
\]
as required.
\end{proof}

Fix an irreducible factor \(u\) of \(p\) in \(R\), it is prime since \(R\)
is factorial \cite[Tag~0AG0]{Stacks}. The kernel of \(B\to R/uR\)
is a height-one prime of \(B\), and we write \(\gamma\) for its
generator, which depends on \(u\). From now on, write \(q=p^e\) for \(e\geq0\) and set
\[
 C=R/uR=B/(\gamma),\quad J=IC,\quad
 Y_q=C/J^{[q]},\quad A_0=A/uA=Y_1.
\]
Taking \(t=u\) in Proposition~\ref{prop:ordinary-coefficient-pro-system}
gives a natural injection
\begin{equation}\label{eq:coefficient}
 N/uN\ \lhook\joinrel\longrightarrow
             \varprojlim_e \mathrm{H}^2_\m(Y_{p^e}).
\end{equation}
Here the map is ordinary reduction on compatible classes. The powers
\(J^{[q]}\) are cofinal with the ordinary powers, since
\(J^{\ell(q-1)+1}\subset J^{[q]}\subset J^q\) for \(\ell\) generators.
The coordinate at \(q=1\) is zero because \(\mathrm{H}^2_\m(A)=0\).

We record two facts about local rings that are used repeatedly
below.

\begin{lemma}\label{lem:normalization}
\textup{(i)} Let \(S\) be a reduced complete Noetherian local ring
with algebraically closed residue field \(k\). Then \(S\) is Nagata
and its normalization is finite over \(S\), a product of normal
domains. If \(\dim S=1\), each factor is a complete discrete
valuation ring with residue field \(k\).

\textup{(ii)} Let \((S,\mathfrak n)\) be a Noetherian local ring
of depth at least two. The punctured spectrum of its strict
henselization is connected. For any finite cover of this punctured
spectrum by nonempty closed subsets, the graph joining intersecting
members is connected.
\end{lemma}
\begin{proof}
A complete local ring is Nagata \cite[Tag~032W]{Stacks}, and the
normalization of a Nagata ring is finite by definition
\cite[Tag~032R]{Stacks}. Since \(S\) is reduced, its total ring of
fractions is a product of fields indexed by the minimal primes, so
the normalization is a product of normal domains. Each factor is
finite over the complete local ring \(S\), hence complete and local
by the decomposition of finite algebras over a henselian ring.
In dimension one each factor is therefore a discrete valuation
ring with residue field \(k\), since \(k\) is algebraically closed.

For (ii), put \(H=S^{\rm sh}\), \(\mathfrak l=\mathfrak n H\)
and \(X=\Spec H\setminus\{\mathfrak l\}\). By flat base change,
\[
 \mathrm{H}^i_{\mathfrak l}(H)
 \cong \mathrm{H}^i_{\mathfrak n}(S)\otimes_S H=0\quad(i=0,1).
\]
The exact sequence
\[
 0\to\mathrm{H}^0_{\mathfrak l}(H)\to H\to\Gamma(X,\mathcal O_X)
 \to\mathrm{H}^1_{\mathfrak l}(H)\to0
\]
identifies \(\Gamma(X,\mathcal O_X)\) with the local ring \(H\).
Thus \(X\) has no nontrivial idempotent sections and is connected
(cf.~\cite[Theorem~2.2]{HartshorneConn}). A partition of the graph
with no edges between the two parts would disconnect \(X\) by
taking the union of the closed sets in each part.
\end{proof}

\section{Taylor thickenings and Frobenius pullbacks}
\label{sec:taylor}

To detect classes beyond the first coordinate of \eqref{eq:coefficient},
we replace \(x_i\) by \(x_i+z_i\) with \(z_i\) nilpotent.
The two truncations serve complementary purposes. Total-degree
truncations let us compare sections over \(R\) and differentiate
their differences. After reduction modulo \(u\), rectangular
truncations identify the same comparison with one on Frobenius
pullbacks via \eqref{eq:taylor-reduce}.

Let \(\mathfrak t\) be a prime of \(A\) with \(\dim A/\mathfrak t>0\).
Put \(L=A/\mathfrak t\) and let \(L^+\) be the integral closure of
\(L\) in an algebraic closure of its fraction field. Set
\(P=\widehat{L^+}^{\,p}\), the \(p\)-adic completion of \(L^+\). When \(p=0\)
in \(L\), \(P=L^+\) is a perfect domain.
Write \(P^\flat=\varprojlim_F P/pP\) and \(W_P=W(P^\flat)\).
Let \(\theta:W_P\to P\) be Fontaine's canonical surjection,
characterized by \(\theta([x])=x^\sharp\) for \(x\in P^\flat\).
Here \(x^\sharp=\lim_{n\to\infty}\widetilde{x}_n^{p^n}\), where
\(\widetilde{x}_n\in P\) is any lift of the \(n\)-th coordinate of
\(x=(x_0,x_1,\ldots)\).

Choose compatible \(p\)-power roots of the images of the \(x_i\) in \(L^+\).
The lift \(\rho:S\to W_P\) constructed below sends each \(x_i\)
to the corresponding Teichm\"uller representative.
Let \(\rho_z\) be Taylor substitution \(x_i\mapsto x_i+z_i\)
followed by \(\rho\) on the coefficients. Write
\(\mathfrak z=(z_1,\ldots,z_d)\). Define
\[
 M_{[a]}(P)=W_P[z]/(\mathfrak z^a,\rho_z(f)),\quad
 M_q(P)=W_P[z]/(z_1^q,\ldots,z_d^q,\rho_z(f)).
\]
These are \(R\)-algebras through \(\rho_z\), and the two systems
are cofinal. Both reduce to \(P\) upon setting all \(z_i=0\).

In both characteristics \(P\) is local with residue field \(k\).
Indeed \(L\) is henselian and
\(L^+\) is a filtered union of finite local extension domains.
In mixed characteristic, \(p\)-adic completion preserves the
reduction modulo \(p\) and \(p\) is in the Jacobson radical.
For any \(u\mid p\), quotienting the isomorphism modulo \(p\)
by \(u\) gives \(P/uP=L^+/uL^+\).

In mixed characteristic \(P\) is perfectoid. Indeed, for
\(\pi=p^{1/p}\) we have \(\pi^p=p\), so \(\pi\) is regular.
The Frobenius \(L^+/\pi\to L^+/p\) is
surjective by adjoining roots and injective by integral
closedness. The same holds after completion, which preserves the
property of being \(p\)-torsionfree: if \(pa=0\) in the completion,
a representative modulo \(p^{n+1}\) lies in \(p^n L^+\) after
cancelling \(p\), so \(a\) is zero modulo every \(p^n\).

The kernel of \(\theta\) is generated by the nonzerodivisor
\(\xi=p-[p^\flat]\), where \(p^\flat\) is given by compatible
roots of \(p\). Indeed \(\xi\) belongs to the kernel and its image under
\(W_P\to W(k)\) is \(p\). Its second Witt coordinate is therefore
a unit, as \(P^\flat\) is local with residue field \(k\). Now use
\cite[Lemma~3.10 and Remark~3.11]{BMSIntegral}.
In characteristic \(p\) take \(P^\flat=P\), \(\theta\) reduction
and \(\xi=p\).

To construct \(\rho\), we must account for the fact that \(P\) need
not be complete for the ideal generated by the \(x_i\).
Adjoin the \(p^e\)-th roots of the variables to \(S\) by monic
equations, with the natural transition maps. The union is
\(p\)-torsionfree and its reduction modulo \(p\) is \(B_{\rm perf}\),
the perfection of \(B\). Its \(p\)-adic completion is
\(W(B_{\rm perf})\) by the uniqueness of strict \(p\)-rings.
The map from the union to \(P\) given by the roots induces
\(B_{\rm perf}\to P^\flat\) by taking the images modulo \(p\)
of all successive roots. Applying Witt vectors gives \(\rho\)
by restriction. In this tower \(x_i\) is the Teichm\"uller lift
of its residue. To see this, compare its \(p^j\)-th root with the
Teichm\"uller lift of that root modulo \(p\), and use
\[
 a\equiv b\bmod p\ \Longrightarrow\
 a^{p^j}\equiv b^{p^j}\bmod p^{j+1}.
\]
The same argument shows that \(\rho\) has the canonical restriction
to \(V\). The map from the tower to \(P\) and the composite through
\(\theta\) agree modulo \(p\), hence on every Teichm\"uller lift
by the same congruence. By completeness they agree everywhere.

We have \(\rho(f)=\varepsilon\xi\) for a unit \(\varepsilon\).
Indeed \(\rho(f)\in\ker\theta\). Each \(\rho(x_i)\) has
image zero in \(W(k)\). Thus \(\rho(f)\) and \(\xi\) both map to
\(p\), and their quotient maps to \(1\).

We shall use
\begin{equation}\label{eq:depth-absolute}
 \mathrm{H}^i_\m(P)=0 \quad (i<\dim L).
\end{equation}
This is the Cohen--Macaulay theorem of Hochster--Huneke
\cite[Theorem~1.1]{HH} in positive characteristic and of Bhatt
\cite[Corollary~5.17 and Remark~5.18]{BhattCMPlus} in mixed
characteristic. A system of parameters of \(L\) computes the
support on \(P\). When \(u\ne0\) in \(L\), it is regular on
\(P\), since \(P\) is either a domain of characteristic \(p\)
or \(p\)-torsionfree and \(u\mid p\).

In either truncation the graded pieces for the
\(\mathfrak z\)-adic filtration are sums of copies of \(P\).
In fact on the associated graded of the truncated polynomial
ring multiplication by the equation is multiplication by
\(\varepsilon\xi\), which is injective. Thus the order of
a nonzero product with the equation is the order of the other
factor, so the graded pieces for the quotient by the equation
are again sums of copies of \(P\). In particular
\eqref{eq:depth-absolute} holds also for the truncations, and
\(I\) maps into \(\mathfrak z\).
The residue homomorphism \(W_P\to W(k)\), with \(z_i\mapsto x_i\),
gives augmentations
\[
 M_{[a]}(P)\to R/\m^a,\quad M_q(P)\to R/(x_i^q)_i.
\]
They are \(R\)-linear, since evaluation of the Taylor coefficients
at zero recovers the original series.

A \(V\)-derivation \(\partial\) of \(R\) extends to localizations
and satisfies \(\partial(I^{n+1})\subseteq I^n\). On the
\v{C}ech complexes it therefore induces compatible additive maps
from level \(n+1\) to level \(n\). The resulting action on \(N\)
satisfies \(\partial(an)=\partial(a)n+a\partial(n)\).

\begin{lemma}\label{lem:taylor-natural}
The total degree truncations are functorial for the maps of
absolute integral closures over \(A\), with the choices just made.
The maps commute with augmentation. For \(q=p^e\) there are
natural isomorphisms
\begin{equation}\label{eq:taylor-reduce}
 M_q(P)/uM_q(P)\simeq C\otimes_{B,F_B^e}(P/uP).
\end{equation}
Here the maps on rectangular truncations are taken after reduction
modulo \(u\). The transitions on the right are
\(b\otimes t\mapsto b\otimes t^p\) from \(pq\) to \(q\).
Every \(V\)-derivation \(\partial\) of \(R\) induces compatible
derivations \(M_{[a+1]}(P)\to M_{[a]}(P)\), relative to the
quotient maps. They commute with the structural maps and with
augmentation, where on the targets of the augmentations we use
\(\partial:R/\m^{a+1}\to R/\m^a\).
\end{lemma}
\begin{proof}
For a map \(P\to P'\), let \(\sigma:W_P\to W_{P'}\) be the
induced map and use primes for the target choices. Send
\[
 z_i\longmapsto z_i+\rho'(x_i)-\sigma\rho(x_i).
\]
The difference belongs to \((\xi')\), hence belongs to
\(\mathfrak z\) in the target, since the constant term of
\(\rho'_z(f)\) is a unit times \(\xi'\).
The resulting map from the truncated polynomial ring respects
the structural maps on \(S\). To check this on power series, the
two maps to \(M_{[a]}(P')\) agree on \(V,x_i\) and modulo
\(\mathfrak z\). Modulo \(p^b\), powers \(p^j\) of elements
congruent modulo \(\mathfrak z\) agree for \(j\gg a,b\), by
binomial expansion. Every element of \(S\) modulo \(p^b\) is a sum
of terms \(p^l x^\alpha s^{p^j}\), by the Frobenius basis modulo
\(p\) and successive approximation. Thus the two maps agree
modulo every \(p^b\). The target is separated. In mixed
characteristic its finite filtration has \(p\)-torsionfree
separated factors, so the filtered pieces are \(p\)-saturated
and separated by induction. In characteristic \(p\) on the
coefficient domain a power of \(p\) kills the truncation.
Thus the substitution respects the defining relation
\(\rho_z(f)=0\). Substitutions
compose by addition of the differences, and these differences
vanish upon augmentation.

Put \(b_i=\rho(x_i)\bmod p\). There is an isomorphism
\[
 B\otimes_{B,F_B^e}P^\flat
 \longrightarrow P^\flat[z]/(z_i^q)_i,\quad
 x_i\otimes1\longmapsto b_i+z_i,\quad 1\otimes t\longmapsto t^q.
\]
Indeed, the Taylor map on the first factor is balanced with
\(t\mapsto t^q\) on the second, since taking \(q\)-th powers kills
the Taylor variables. As a right \(P^\flat\)-module the source has
basis \(x^\alpha\otimes1\), \(0\le\alpha_i<q\). Their images
\((b+z)^\alpha\) form a basis by triangularity and the bijectivity
of Frobenius on \(P^\flat\). Modulo \(u\)
one imposes the ideal \((f,\widetilde u)\) of \(S\), where
\(\widetilde u\) lifts \(u\). This ideal is the inverse image
of \((\gamma)\) modulo \(p\). Thus the left factor becomes \(C\).
On the right, let \(B\) act on \(P^\flat\) via \(\rho\bmod p\).
Since \(\rho(f)=\varepsilon\xi\), the image of \(\bar g\) generates
the kernel of \(P^\flat\to P/pP\). The image of
\(\overline{\widetilde u}\) maps to \(u\bmod pP\). Hence
\[
 \ker(P^\flat\to P/uP)
   =(\bar g,\overline{\widetilde u})P^\flat
   =\gamma P^\flat.
\]
For every \(t\in P^\flat\), the balancing relation gives
\(1\otimes\gamma t=\gamma^q\otimes t=0\) in
\(C\otimes_{B,F_B^e}P^\flat\). Thus the quotient map induces
\[
 C\otimes_{B,F_B^e}P^\flat
 \xrightarrow{\sim} C\otimes_{B,F_B^e}(P^\flat/\gamma P^\flat)
 \cong C\otimes_{B,F_B^e}(P/uP).
\]
This proves \eqref{eq:taylor-reduce}. After reduction the
substitutions respect rectangular powers since \(\xi'\) is in
\(\mathfrak z\) and every element of this ideal has zero
\(q\)-th power there. The formula on pure tensors verifies both
naturality and the transitions. In particular the map from
\(Y_q=C\otimes_{B,F_B^e} A_0\) is induced by \(A_0\to P/uP\).

Finally differentiate with constant Witt coefficients and send
\(z_i\) to \(\rho_z(\partial x_i)\), using arbitrary lifts of
\(\partial x_i\) to \(S\). The chain rule gives zero on the
equation in the target and gives the required action on \(R\).
The chain rule on \(S\) holds for formal series by termwise
Taylor expansion and the continuity of derivations of \(R\),
which send \(\m^{b+1}\) into \(\m^b\). This operator lowers
precision by one. The substitution differences are constant
for it, proving compatibility including at the augmentations.
\end{proof}

\section{Dimension bounds for the comparison kernels}
\label{sec:diagram}

Local sections extending separately on two branches may disagree at
a common point. We measure their differences by a two-term complex
and choose its edges to control the kernels on local cohomology.

For each minimal prime \(v\) of \(A\), let \(P_v=\widehat{(A/v)^+}^{\,p}\).
We call \(v\) horizontal if \(p\notin v\) and vertical otherwise.
As in the proof of Lemma~\ref{lem:torsion}, localization gives
\(0=\depthop A_v\geq\depthop A-\dim A/v\), so \(\dim A/v\geq3\).
An edge \(\alpha:v\to w\) consists of a prime \(\mathfrak t\)
with \(v+w\subseteq\mathfrak t\), \(\dim A/\mathfrak t\geq 2\),
and a pair of maps over \(A\)
\begin{equation}\label{eq:paired-extensions}
 (A/v)^+\longrightarrow(A/\mathfrak t)^+
                  \longleftarrow(A/w)^+ .
\end{equation}
We allow loops and repeated edges.
Write \(E_\alpha=\widehat{(A/\mathfrak t)^+}^{\,p}\).
A finite family of edges gives a complex of \(C\)-modules
in degrees zero and one
\[
 \DD=\left[\bigoplus_v P_v/uP_v
       \xrightarrow{\delta}\bigoplus_\alpha E_\alpha/uE_\alpha\right],
 \quad \delta(b)_\alpha=b_w|_{E_\alpha/uE_\alpha}
                        -b_v|_{E_\alpha/uE_\alpha}.
\]
The diagonal map \(A_0\to\DD\) commutes with Frobenius.
For a bounded complex we compute local cohomology by taking
the total complex of its augmented \v{C}ech complex.
In particular, for \([P\to E]\) in degrees zero and one, the
short exact sequence of complexes
\(0\to E[-1]\to[P\to E]\to P\to0\) gives
\[
 \mathrm{H}^{i-1}_\m(P)\to\mathrm{H}^{i-1}_\m(E)\to
 \mathrm{H}^i_\m([P\to E])\to
 \mathrm{H}^i_\m(P)\to\mathrm{H}^i_\m(E).
\]

\begin{proposition}\label{prop:diagram-dimension}
One can choose finitely many edges so that, for \(i=2,3\), the
kernel
\[
 K_i=\ker\bigl(\mathrm{H}^i_\m(A/uA)\longrightarrow \mathrm{H}^i_\m(\DD)\bigr)
\]
satisfies
\[
 \dim \mathbb{D}_R\bigl(C\cdot F^h(K_i)\bigr)\leq i-2
 \quad\text{for all sufficiently large }h.
\]
In particular \(C\cdot F^h(K_2)\) has finite length for large \(h\),
since a module whose dual has dimension zero has finite length.
All chosen edges can be taken with \(\dim A/\mathfrak t=2\), the
smallest value allowed in the definition of an edge; this is the
choice made from now on. Adding further edges preserves the bounds.
\end{proposition}

The bound for \(K_3\) lets us lift classes from \(N/uN\) in
Section~\ref{sec:comparison}. The bound for \(K_2\) reduces their
description to finitely many Frobenius-fixed classes in Theorem~\ref{thm:fixed}.

Both maps in \eqref{eq:paired-extensions} are surjective.
Indeed, lift a monic equation for an element of \((A/\mathfrak t)^+\)
to \(A/v\) and split it in \((A/v)^+\). Since the target is a domain,
one root maps to the given element. The same argument applies to the
map from \((A/w)^+\).

By the quotient dimension of a prime \(\mathfrak r\) of \(A\) we mean
\(\dim A/\mathfrak r\). For the dimension bounds in
Proposition~\ref{prop:diagram-dimension}, we need to compare branches
at primes of quotient dimension one or two. At all but finitely
many such primes, the map on first local cohomology is already
injective for every finite injective extension of the reduced ring.
We choose edges to detect discrepancies at the exceptional primes
(Lemma~\ref{lem:branch-kernel}) and use Lemma~\ref{lem:localtest}
to pass from these local comparisons to the dimension bounds.

Write \(D=(A/uA)_{\mathrm{red}}\).
Let \(D^\nu\) be the
normalization of \(D\). It is a finite product of normal domains
finite over \(D\), by Lemma~\ref{lem:normalization}(i).
We identify primes of \(D\) with their
inverse images in \(A\). Put
\[
 \Sigma=\{\mathfrak r\in\operatorname{Ass}_D(D^\nu/D):
                         \dim A/\mathfrak r\in\{1,2\}\}.
\]
For a prime \(\mathfrak r\) with \(\dim A/\mathfrak r\in\{1,2\}\) outside
\(\Sigma\), and any finite injective extension \(D\to E\), the map
\begin{equation}\label{eq:away-branches}
 \mathrm{H}^1_{\mathfrak r}(D_{\mathfrak r})\longrightarrow
 \mathrm{H}^1_{\mathfrak r}(E_{\mathfrak r})
\end{equation}
is injective. Since
\(\mathrm{H}^0_{\mathfrak r}((D^\nu/D)_{\mathfrak r})=0\), the map
to the corresponding cohomology of \(D^\nu\) is injective.
For each minimal prime of \(D\), choose a prime of \(E\) above it
and normalize the quotient domain. The product \(E'\) of the
resulting rings receives maps from \(E\) and \(D^\nu\), and is
finite and injective over \(D^\nu\). It suffices to check injectivity
from \(D^\nu\) to \(E'\) at each prime over \(\mathfrak r\).
Here one uses the decomposition of cohomology supported on finitely
many closed points into the direct sum of the corresponding local
groups. In dimension at least two the source is zero by normality.
In dimension one localize \(D^\nu\) at the prime in
question, obtaining a discrete valuation ring \(O\).
The corresponding localization of \(E'\) is a finite semilocal
extension domain \(S'\) of \(O\). For a uniformizer \(\pi\),
the map \(O[1/\pi]/O\to S'[1/\pi]/S'\) is injective since
\(S'\cap\operatorname{Frac}O=O\). This proves \eqref{eq:away-branches}.

Fix \(\mathfrak r\in\Sigma\). Put
\(H_{\mathfrak r}=A_{\mathfrak r}^{\rm sh}\), with maximal ideal
\(\mathfrak l\), and write
\[
 T=(H_{\mathfrak r}/uH_{\mathfrak r})_{\mathrm{red}},\quad
 T_j=(H_{\mathfrak r}/(\eta_j,u))_{\mathrm{red}},
\]
where \(\eta_j\) runs over the minimal primes of \(H_{\mathfrak r}\).
The contractions \(v_j=\eta_j\cap A\) are minimal by flat going
down. If \(\dim T=0\), the local group in degree one is zero
and there is nothing to prove. Otherwise keep only indices with \(\dim T_j>0\).
The map \(T\to\prod_j T_j\) is injective,
since every minimal prime of \(T\) is nonmaximal and contains
the image of some \(\eta_j\) with \(\dim T_j>0\).

If \(\dim A/\mathfrak r=1\), the depth inequality gives
\(\depthop A_{\mathfrak r}\geq
\depthop A-1\geq 2\).
The same lower bound for the depth holds for \(H_{\mathfrak r}\) by flatness. Thus every component
of \(\Spec H_{\mathfrak r}\) has dimension at least two and every \(T_j\)
has positive dimension. The punctured spectrum \(\Spec H_{\mathfrak r}\setminus
\{\mathfrak l\}\) is connected by Lemma~\ref{lem:normalization}(ii).
Join \(j\) and \(j'\) if some
prime \(\mathfrak s\ne\mathfrak l\) contains
\(\eta_j+\eta_{j'}\). The punctured components form a finite
closed cover by nonempty sets, so the graph is connected by the same lemma.
Choose a spanning tree and one such prime for each of its edges.
If \(u\in\mathfrak s\), the components already meet on the
punctured spectrum of \(T\), and this pair requires no new edge in
\(\DD\). For the other pairs we may enlarge \(\mathfrak s\), still
avoiding \(u\), so that \(\dim H_{\mathfrak r}/\mathfrak s=1\). Indeed take
a maximal prime avoiding \(u\) above the given prime. If the
quotient had dimension at least two, a parameter sequence
beginning with \(u\) would give a larger such prime by taking
a minimal prime over the other parameters. Now
\(\mathfrak t=\mathfrak s\cap A\)
satisfies \(\mathfrak t\subsetneq\mathfrak r\) since
\(\mathfrak r H_{\mathfrak r}=\mathfrak l\). In fact
\(\dim A/\mathfrak t=2\). The local map
\(A_{\mathfrak r}/\mathfrak t A_{\mathfrak r}\to H_{\mathfrak r}/\mathfrak s\)
has zero-dimensional fibres, and the dimension formula here
can also be seen by descent to a pointed \'etale neighbourhood.
In detail, descend generators of \(\mathfrak s\) to a single
local \'etale neighbourhood. The descended ideal contracts from
\(\mathfrak s\) by faithful flatness and is prime. The local map from the neighbourhood to the strict
henselization is flat with closed fibre a field, hence the
quotient has the same dimension as \(H_{\mathfrak r}/\mathfrak s\).
The ring \(A_{\mathfrak r}/\mathfrak tA_{\mathfrak r}\) is
universally catenary, and the dimension formula for this
essentially finite type extension of domains gives
\(\dim A_{\mathfrak r}/\mathfrak t A_{\mathfrak r}=1\), both
residue extensions being algebraic.
Catenarity of \(A/\mathfrak t\) gives the assertion.

If \(\dim A/\mathfrak r=2\), choose any tree on the retained
indices. For each pair in the tree use \(\mathfrak s=\mathfrak l\)
and \(\mathfrak t=\mathfrak r\). In this case we include an edge
in \(\DD\) for every pair in the tree, even though
\(u\in\mathfrak s\).

Choose \(O_j=(H_{\mathfrak r}/\eta_j)^+\) for every retained index, and
\(Z=(H_{\mathfrak r}/\mathfrak s)^+\) for each required pair.
These rings are local, since they are domains integral over
henselian local domains. There are surjections \(O_j\to Z\) and
\(O_{j'}\to Z\) over \(H_{\mathfrak r}\). Indeed, quotient by a prime over
\(\mathfrak s\) and identify the resulting domain with \(Z\).
The quotient is integral over \(H_{\mathfrak r}/\mathfrak s\) and every monic
polynomial splits there. Choose embeddings \((A/v_j)^+\to O_j\)
over \(A\) by extending embeddings of fraction fields.
Let \(Z_0\) be the integral closure of \(A/\mathfrak t\) in \(Z\).
Both branch images lie in \(Z_0\). Conversely, each \(z\in Z_0\)
satisfies a monic polynomial over \(A/\mathfrak t\). Lifting its
coefficients to either branch and factoring there gives
\(\prod_i(z-a_i)=0\) in \(Z\), with all \(a_i\) in that branch image.
Since \(Z\) is a domain, \(z=a_i\) for some \(i\). Thus both images
equal \(Z_0\). Identifying \(Z_0\) with \((A/\mathfrak t)^+\) gives
\[
\begin{array}{ccccc}
(A/v_j)^+&\twoheadrightarrow&(A/\mathfrak t)^+&
 \twoheadleftarrow&(A/v_{j'})^+\\
\big\downarrow&&\big\downarrow&&\big\downarrow\\
O_j&\twoheadrightarrow&Z&\twoheadleftarrow&O_{j'} .
\end{array}
\]
The vertical maps are inclusions. The top row is the edge
\eqref{eq:paired-extensions} associated to this pair.
Use the union of these finite families over \(\mathfrak r\in\Sigma\).

Let \(\DD_{\mathrm{red}}\) denote the diagram obtained by
reducing all the vertex and edge rings. Its terms are integral over
\(D\): reduction modulo \(p\) is unchanged by \(p\)-adic
completion, as one sees by writing a compatible system as a convergent
sum \(\sum_{n\geq0}p^n a_n\) and separating the constant term.
Now use \(u\mid p\). The diagonal map to the product of the reduced
vertex rings is injective by lying over. Write
\(\DD_{\mathrm{red}}=\varinjlim_\lambda \DD_\lambda\)
as a filtered union of finite diagrams
\[
 \DD_\lambda=
 \left[\bigoplus_v V_v\longrightarrow\bigoplus_\alpha \mathcal W_\alpha\right].
\]
Here we take finite \(D\)-subalgebras of the respective rings,
requiring the two images of the incident vertex algebras to lie in
the edge algebra. This is possible by integrality.

\begin{lemma}\label{lem:branch-kernel}
For each \(\lambda\) and each prime \(\mathfrak r\) of \(D\)
with \(\dim A/\mathfrak r\in\{1,2\}\), the kernel of
\[
 \mathrm{H}^1_{\mathfrak r}(D_{\mathfrak r})\longrightarrow
 \mathrm{H}^1_{\mathfrak r}((\DD_\lambda)_{\mathfrak r})
\]
is killed by an iterate of Frobenius. For these primes outside
\(\Sigma\), the map is injective.
\end{lemma}
\begin{proof}
Projection to the vertex term and \eqref{eq:away-branches}
give the last assertion. For \(\mathfrak r\in\Sigma\) use the
notation of the construction. Strict henselization commutes with
quotients and preserves reduced rings, so \(T\) is faithfully flat
over \(D_{\mathfrak r}\). Cohomology with support commutes with
this base change, compatibly with Frobenius. We may assume
\(\dim T>0\). Write \(\Gamma^\circ(S)\) for sections of a finite
\(T\)-algebra \(S\) over the punctured spectrum of \(T\).
A class in the kernel over \(T\) is represented by a section
\(x\in\Gamma^\circ(T)\). Its image at each vertex is the
restriction of some \(b_v\in V_v\otimes_D T\), and the \(b_v\)
can be chosen to agree in \(\mathcal W_\alpha\otimes_D T\) along every edge.
Indeed, in the total augmented \v{C}ech complex the image of
the cocycle is zero in cohomology precisely when it is the
differential of a degree-zero cochain \((b_v)_v\).
Its edge component is zero, giving the agreement.

Write \(x_j\) for the restriction to \(\Gamma^\circ(T_j)\).
Use the embedding into \(O_j\) to map \(V_{v_j}\otimes_D T\)
to \((O_j/uO_j)_{\mathrm{red}}\), and denote the image by
\(S_j\). It is a finite local algebra over \(T_j\).
Indeed, \(T_j\) is henselian and the image has no nontrivial
idempotents since the target is local. The map \(T_j\to S_j\)
is injective by lying over for \(H_{\mathfrak r}/\eta_j\to O_j\).
Thus its map on sections over the puncture is injective as well.
We use the following observation twice. For a finite extension
\(A'\subseteq S\) of finite \(T\)-algebras, put \(Q=S/A'\).
Since \(\mathrm{H}^0_{\mathfrak l}(Q)\) has finite length, the
intersections below stabilize and hence, by Krull's intersection
theorem, vanish for \(N\gg0\):
\[
 \mathrm{H}^0_{\mathfrak l}(Q)\cap\mathfrak l^N Q=0.
\]
Choose \(b\) with \((\sqrt{\mathfrak l S})^{p^b}\subseteq\mathfrak l^N S\).
Suppose \(s\in S\) comes from \(A'\) locally off the closed point
and \(s-r\in\sqrt{\mathfrak l S}\) for some \(r\in A'\). Then
\[
 s^{p^b}-r^{p^b}=(s-r)^{p^b}\in\mathfrak l^N S.
\]
Thus the class of \(s^{p^b}\) lies in the displayed intersection,
so \(s^{p^b}\in A'\), with \(b\) independent of \(s\).

First apply this observation to \(T_j\subseteq S_j\).
The image \(s_j\) of \(b_{v_j}\) restricts to the pullback of \(x_j\).
The residue extension is finite purely inseparable since the residue
field of \(T_j\) is separably closed. Hence for a fixed \(a\),
\(s_j^{p^a}\) agrees with an element of \(T_j\) modulo
\(\sqrt{\mathfrak l S_j}\). Applying the observation to \(s_j^{p^a}\)
and taking a common exponent gives \(y_j=s_j^{p^e}\in T_j\)
restricting to \(x_j^{p^e}\).

We claim that all \(y_j\) have the same residue. For a pair
requiring no edge, their images in the positive-dimensional
domain \(H_{\mathfrak r}/\mathfrak s\) agree on its puncture and hence in
that ring. For a pair with a chosen edge, the agreement of
the \(b_v\) gives equality of the images of \(y_j,y_{j'}\) in
\((Z/uZ)_{\mathrm{red}}\), since the vertex maps there factor
through the chosen edge. They therefore have equal residues.
The claim follows along the tree.

Now apply the observation to \(T\subseteq S=\prod_j T_j\).
On the puncture, \(y=(y_j)\) comes from \(x^{p^e}\).
Lifting the common residue to \(r\in T\) gives
\[
 y-r\in\prod_j\mathfrak l T_j=\sqrt{\mathfrak l S},
 \quad\text{so}\quad y^{p^c}\in T
\]
for a fixed \(c\). By injectivity on sections, this element
restricts to \(x^{p^{e+c}}\). Both exponents are independent of \(x\).
\end{proof}

We record the localization criterion used here and in
Section~\ref{sec:generic-descent}. Consider a sequence
\[
           X\longrightarrow Y\longrightarrow Z
\]
of bounded complexes of finite \(B\)-modules with zero composite.
Suppose the complexes have Frobenius actions commuting with the
maps. Write \(P_i\) for the middle homology after applying
\(\mathrm{H}^i_\m(-)\). For \(\mathfrak r\in\Spec B\) of quotient
dimension \(j\), write \(P_{i,\mathfrak r}^{\rm loc}\) for
the middle homology obtained by first localizing the three
complexes and then applying \(\mathrm{H}^{i-j}_{\mathfrak rB_{\mathfrak r}}(-)\).

\begin{lemma}\label{lem:localtest}
The localization of \(\mathbb{D}_B(BF^h P_i)\) at \(\mathfrak r\) is
zero if and only if \(F^h\) kills \(P_{i,\mathfrak r}^{\rm loc}\).
\end{lemma}
\begin{proof}
By local duality \cite[Tag~0AAK]{Stacks},
\(\mathbb{D}_B(P_i)\) is the middle homology of
\[
 \Ext_B^{d-i}(Z,B)\longrightarrow
 \Ext_B^{d-i}(Y,B)\longrightarrow\Ext_B^{d-i}(X,B).
\]
Here and below Ext of a complex means the cohomology of derived
Hom. Replacing the three arguments by their restrictions of
scalars under \(F_B^h\) gives \(\mathbb{D}_B(F_*^hP_i)\), since Frobenius
is finite and restriction of scalars commutes with the local
cohomology calculation. The maps \(X\to F_*^hX\), and similarly
for \(Y,Z\), give the dual of \(P_i\to F_*^hP_i\).
Localize these finite Ext modules at \(\mathfrak r\) and complete.
Both operations are exact. Local duality over the ring of
dimension \(d-j\) gives the dual of the Frobenius map on
\(P_{i,\mathfrak r}^{\rm loc}\), since
\((d-j)-(d-i)=i-j\). Thus the dual of the image with twisted
scalar action vanishes at \(\mathfrak r\) precisely when the
local map is zero. Passing to the ordinary span does not change
the radical of the annihilator, and Matlis duality preserves
annihilators. This proves the assertion.
\end{proof}

\begin{proof}[Proof of Proposition~\ref{prop:diagram-dimension}]
Fix \(i=2\) or \(3\), and set
\[
 K_{i,\lambda}^{\mathrm{red}}=\ker\bigl(\mathrm{H}^i_\m(D)\to \mathrm{H}^i_\m(\DD_\lambda)\bigr).
\]
For fixed \(\lambda\), choose a common exponent \(e\) in
Lemma~\ref{lem:branch-kernel} for the finitely many relevant
primes in \(\Sigma\). We prove
\(\dim \mathbb{D}_R(C\cdot F^e(K_{i,\lambda}^{\mathrm{red}}))\le i-2\).
Apply Lemma~\ref{lem:localtest} to
\(0\to D\to\DD_\lambda\). At a prime of quotient
dimension \(j>i\) the local degree is negative. For \(j=i\)
only the degree-zero kernel survives, and the diagonal map into
the vertex term is injective, so that kernel is zero. For
\(j=i-1\) use Lemma~\ref{lem:branch-kernel}.
This proves the claim.
Since the \v{C}ech complex commutes with filtered colimits,
\[
 K_i^{\mathrm{red}}:=\ker(\mathrm{H}^i_\m(D)\to
 \mathrm{H}^i_\m(\DD_{\mathrm{red}}))
 =\bigcup_\lambda K_{i,\lambda}^{\mathrm{red}}.
\]
To obtain a uniform exponent, put \(\mathrm H_i=\mathrm H^i_\m(D)\) and
\[
 \widetilde K_{i,\lambda}=\bigcup_{n\ge0}
 (F^n)^{-1}(K_{i,\lambda}^{\mathrm{red}}).
\]
Frobenius is injective on \(\mathrm H_i/\widetilde K_{i,\lambda}\)
by construction. Since \(D\) is \(F\)-finite and \(\mathrm H_i\)
is Artinian, Blickle and B\"ockle \cite[Theorem~5.3(c)]{BlickleBoeckle}
give only finitely many distinct \(\widetilde K_{i,\lambda}\).
This directed family therefore has a largest member, say at \(\lambda_0\).
In \(\mathrm H_i/K_{i,\lambda_0}^{\mathrm{red}}\) the submodule
\(\widetilde K_{i,\lambda_0}/K_{i,\lambda_0}^{\mathrm{red}}\)
consists precisely of the elements killed by some iterate of \(F\).
By \cite[Theorem~5.3(a)]{BlickleBoeckle} a single \(F^b\) kills it.
Thus, taking \(e\) for the diagram at \(\lambda_0\), we obtain
\[
 K_i^{\mathrm{red}}\subseteq\widetilde K_{i,\lambda_0}
 \quad\Longrightarrow\quad
 C\cdot F^{e+b}(K_i^{\mathrm{red}})
 \subseteq C\cdot F^e(K_{i,\lambda_0}^{\mathrm{red}}).
\]
The dimension bound follows by Matlis duality.
The image of \(K_i\) in \(\mathrm{H}^i_\m(D)\) lies in \(K_i^{\mathrm{red}}\).
Since the nilradical of \(A_0\) is nilpotent, some \(F^a\) on
\(A_0\) factors through \(D\). Write
\(\psi:\mathrm{H}_i\to\mathrm{H}^i_\m(A_0)\) for the induced
\(p^a\)-semilinear map and put \(S_i=C\cdot F^{e+b}(K_i^{\mathrm{red}})\).
The composite of reduction with \(\psi\) is \(F^a\). Hence for
\(x\in K_i\), with image \(\bar x\in K_i^{\mathrm{red}}\), we have
\[
 F^{e+b+a}x=\psi(F^{e+b}\bar x),\quad F^{e+b}\bar x\in S_i.
\]
Put \(T_i=C\cdot F^{e+b+a}(K_i)\). Semilinearity gives
\[
 r\in\operatorname{Ann}_B S_i
 \ \Longrightarrow\ r^{p^a}T_i=0
 \ \Longrightarrow\ r\in\sqrt{\operatorname{Ann}_B T_i}.
\]
Both modules are Artinian and Matlis duality preserves annihilators.
Their finite duals therefore satisfy
\[
 \dim\mathbb D_B(T_i)\le\dim\mathbb D_B(S_i)\le i-2.
\]
The same bound holds for all larger exponents by Frobenius stability of \(K_i\).

Adding edges gives a projection of complexes onto the original
diagram, compatible with the diagonal maps from \(A_0\).
Thus the comparison kernels can only decrease, preserving the bounds.
The construction above uses only edges of quotient dimension two.
\end{proof}

\section{Injectivity on inverse limits of Frobenius pullbacks}\label{sec:curves}

We use the following injectivity criterion to lift classes in
Section~\ref{sec:comparison} and to descend them to the degree-two kernel
in Section~\ref{sec:generic-descent}.

Let \(B=k[[x_1,\ldots,x_d]]\), where \(k\) is algebraically closed,
and let \(0\ne\gamma\in\mathfrak m_B\) with \(C=B/(\gamma)\) a domain.
Frobenius on \(B\) is flat by Kunz's theorem
\cite[Tag~0EC0]{Stacks} and finite since \(k\) is perfect.
A Frobenius action on a \(B\)-module \(Z\) is an additive map
\(F:Z\to Z\) satisfying \(F(bz)=b^pF(z)\). Put
\[
 F_B^{e*}Z=B\otimes_{B,F_B^e}Z,\quad
 \LL_B(Z)=\varprojlim_e F_B^{e*}Z,
\]
with transition \(b\otimes z\mapsto b\otimes F(z)\) from level
\(e+1\) to level \(e\). Write \(\LL=\LL_B\) when \(B\) is fixed.
If \(\gamma Z=0\), then \(\gamma^{p^e}F_B^{e*}Z=0\).
The next lemma shows that no nonzero family killed by \(\gamma\)
survives in the limit under the stated dimension bound.

\begin{lemma}\label{lem:curve-injectivity}
Suppose that \(Z\) is Artinian over \(B\), that \(\gamma Z=0\),
and that \(\dim \mathbb{D}_B(Z)\leq 1\). Then multiplication by \(\gamma\)
on \(\LL(Z)\) is injective. The conclusion also holds if
\(Z\) has a finite Frobenius-stable filtration whose factors
satisfy these conditions or are killed by an iterate of Frobenius.
\end{lemma}

The following lemma reduces the one-dimensional case to ordinary
Frobenius, up to a kernel controlled by a finite-length module.

\begin{lemma}\label{lem:semilinear-dvr}
Let \(O=k[[t]]\), \(K=k((t))\), and let \(Y=(K/O)^s\) carry
the action \(F(v)=\Phi v^{[p]}\), where \(\Phi\in\operatorname{Mat}_s(O)\)
and brackets denote coordinatewise powers. There are a finite
extension \(K'/K\) with valuation ring \(O'\), an integer \(h\ge0\)
and an exact sequence of \(O\)-modules
\[
 0\longrightarrow L\longrightarrow Y\xrightarrow{W}(K'/O')^h
\]
compatible with ordinary Frobenius on the target, such that
\(O\cdot F^n(L)\) has finite length for some \(n\ge0\).
\end{lemma}
\begin{proof}
Define \(F\) on \(E=\overline K^s\) by the same formula.
Since \(\overline K\) is perfect,
the images and kernels of the iterates of \(F\) are vector subspaces.
Choose \(n\) so that both chains have stabilized. Then
\[
 E=\operatorname{im}F^n\oplus\ker F^n.
\]
Indeed, \(F\) is surjective and hence bijective on its stable
image, and the dimensions add to \(s\) by semilinear rank--nullity.
If the stable image is zero, take \(h=0\), \(K'=K\) and \(L=Y\).
Then \(F^n(L)=0\). Otherwise let \(h=\dim\operatorname{im}F^n>0\).
On this space \(F-1\) has kernel of order \(p^h\) by the proof of
\cite[Tag~0A3L]{Stacks}. An \(\F_p\)-basis of this kernel is a
basis of the stable image over \(\overline K\). Indeed, in a shortest
relation normalize one coefficient to \(1\). Subtracting the relation
from its Frobenius transform gives a shorter one unless every
coefficient lies in \(\F_p\), contradicting independence in either case.

Let \(U\) have these basis vectors as columns and let \(W\) give
their coordinates on the stable image, extended by zero on
\(\ker F^n\). Both summands are \(F\)-stable, so
\(WF(v)=(Wv)^{[p]}\). Since \(F^n\) kills the second summand,
\[
 W\Phi=W^{[p]},\quad F^e(v)=U(Wv)^{[p^e]}\quad(e\ge n).
\]
Choose a finite extension \(K'/K\) containing all entries of \(U,W\)
and let \(O'\) be its valuation ring. If the minimum valuation \(b\)
of the entries of \(W\) were negative, the entries of \(W\Phi\)
would have valuation at least \(b\), whereas the minimum for
\(W^{[p]}\) would be \(pb<b\). Hence \(W\) is integral and induces
an equivariant map \((K/O)^s\to(K'/O')^h\) with ordinary Frobenius
on the target.

Let \(L\) be its kernel. Choose \(c\ge0\) such that \(t^cU\) has
entries in \(O'\). For any representative \(v\in K^s\) of a class
in \(L\), we have \(Wv\in(O')^h\), whence
\[
 F^n(v)\in t^{-c}(O')^s\cap K^s=t^{-c}O^s.
\]
Thus \(O\cdot F^n(L)\subseteq(t^{-c}O/O)^s\) has finite length.
\end{proof}

We isolate the power series argument used here and in
Section~\ref{sec:detection}. For an \(O\)-module \(M\), write
\(M[[z]]=\prod_{\alpha\in\mathbb N^d}M z^\alpha\).

\begin{lemma}\label{lem:series-detection}
Let \(O=k[[t]]\), \(b\in(tO)^d\) and \(\gamma(b)=0\).
Then multiplication by \(\varphi=\gamma(b+z)\) is injective
on \(M[[z]]\) for every \(O\)-module \(M\).
\end{lemma}
\begin{proof}
Put \(K=k((t))\) and \(E=K/O\). Since \(E\) is the injective
hull of \(k\) over \(O\), maps \(M\to E\) separate points.
Indeed, for \(0\ne m\in M\), the map \(Om\to k\subset E\)
sending \(m\) to \(1\in k\) extends to \(M\).
Applying these maps coefficientwise reduces the assertion to
\(E[[z]]=K[[z]]/O[[z]]\).

The change of variables \(x_i=b_i+z_i\) identifies
\(S=O[[z]]/(\varphi)\) with the domain \(C[[t]]\).
Since \(S/(z)=O\), the ideal \(\mathfrak q=(z)S\) is prime and
\[
 S\hookrightarrow S_{\mathfrak q}
 \hookrightarrow\widehat{S_{\mathfrak q}}
 \cong K[[z]]/(\varphi).
\]
The second arrow is injective by faithful flatness, and the last
identification follows by inverting \(t\) modulo each power of
\((z)\). Thus \(\varphi K[[z]]\cap O[[z]]=\varphi O[[z]]\).
Cancelling the nonzero series \(\varphi\) proves the assertion.
\end{proof}

\begin{proof}[Proof of Lemma~\ref{lem:curve-injectivity}]
We first treat modules of finite length. In dimension one we
pass to the normalization and apply Lemma~\ref{lem:semilinear-dvr}.

The monomials \(x^\alpha\) with \(0\le\alpha_i<p^e\) form a
basis of \(B\) over \(B^{p^e}\). Hence \(F_B^{e*}\) is exact and
preserves Artinian modules, since restriction along \(F_B^e\)
gives a finite direct sum of copies of the original module.
For Artinian \(Z\), the images in each fixed \(F_B^{e*}Z\)
therefore stabilize. The Mittag--Leffler condition then gives
exactness of \(\LL\) on short exact sequences of Artinian
Frobenius modules \cite[Tag~0598]{Stacks}.

For any short exact sequence \(0\to Z'\to Z\to Z''\to0\)
of Frobenius modules, the sequence
\[
 0\to\LL(Z')[\gamma]\to\LL(Z)[\gamma]\to\LL(Z'')[\gamma]
\]
is exact by flatness at each level and left exactness of inverse limits
and of \(\Hom_B(B/(\gamma),-)\). If \(F^a Z=0\), every transition over \(a\) levels
vanishes, so \(\LL(Z)=0\). The filtration assertion follows by induction.

Suppose \(Z\) has finite length. Then
\(F^e(\mathfrak m_B Z)\subseteq\mathfrak m_B^{p^e}Z=0\) for \(e\gg0\).
Let \(V_{\mathrm{st}}\) be the stable image of Frobenius on \(Z/\mathfrak m_B Z\).
Frobenius is bijective on \(V_{\mathrm{st}}\) and nilpotent on the quotient.
For a \(k\)-basis \(v_1,\ldots,v_s\) of \(V_{\mathrm{st}}\), the tensors
\(1\otimes F^{-e}(v_i)\) map to the corresponding tensors at the
preceding level. Hence, by completeness,
\[
 \LL(Z)\cong\LL(V_{\mathrm{st}})\cong
 \varprojlim_e B^s/(x_1^{p^e},\ldots,x_d^{p^e})B^s\cong B^s.
\]

It remains to consider \(\dim B/\operatorname{Ann}_B Z=1\),
since \(Z\) and \(\mathbb{D}_B(Z)\) have the same annihilator.
For \(\mathfrak a=\sqrt{\operatorname{Ann}_B Z}\), the submodule \(\mathfrak a Z\)
is Frobenius-nilpotent. Replace \(Z\) by \(Z/\mathfrak a Z\) and put
\(D=B/\mathfrak a\). Its normalization \(O\) is finite over \(D\),
a product of complete discrete valuation rings with residue field
\(k\), by Lemma~\ref{lem:normalization}(i). Endow \(O\otimes_D Z\)
with the action \(a\otimes z\mapsto a^p\otimes F(z)\).
Let \(L=\ker(Z\to O\otimes_D Z)\). Choose a nonzerodivisor
\(c\in D\) with \(cO\subseteq D\). The composite
\[
 Z\longrightarrow O\otimes_D Z\xrightarrow{a\otimes z\mapsto(ca)z} Z
\]
is multiplication by \(c\). Thus \(L\) is Artinian over the
Artinian ring \(D/cD\) and has finite length. By left exactness
it suffices to treat each factor of \(O\otimes_D Z\), which is
Artinian since \(O\) is finite over \(D\).

Write \(O=k[[t]]\), \(K=k((t))\) on one factor and let \(Y\)
be the corresponding module. Choose \(m\) with \(Y'=t^mY=t^{m+1}Y\).
Then \(F(Y')\subseteq t^{pm}Y\subseteq Y'\), and \(Y/Y'\) has
finite length. Since \(tY'=Y'\), multiplication by \(t\) is injective
on the finite \(O\)-module \(\mathbb D_O(Y')\). Over a discrete
valuation ring this gives
\[
 \mathbb D_O(Y')\cong O^s
 \quad\Longrightarrow\quad Y'\cong E_O(k)^s=(K/O)^s.
\]
By the finite-length case it remains to treat \(Y'\), which we
now denote by \(Y\).
To describe Frobenius on \(Y\), pull back
\(0\to O\to K\to K/O\to0\) along the flat Frobenius of \(O\).
Since \(K=O[1/t]\) and \(O[1/t^p]=K\), this gives
\[
 F_O^*(K/O)\xrightarrow{\ \sim\ }K/O,\quad
 a\otimes\bar b\longmapsto a\overline{b^p}.
\]
Thus the linearization \(F_O^*Y\to Y\) is an endomorphism of
\((K/O)^s\). By Matlis duality over the complete ring \(O\),
\(\operatorname{End}_O(K/O)=O\). Hence \(F=\Phi F_0\) for some
\(\Phi\in\operatorname{Mat}_s(O)\), where \(F_0\) acts by
coordinatewise \(p\)-th powers.

Apply Lemma~\ref{lem:semilinear-dvr} and put \(L_0=O\cdot F^n(L)\).
The two exact sequences
\[
 0\to L_0\to L\to L/L_0\to0,\quad
 0\to L\to Y\xrightarrow{W}(K'/O')^h
\]
are Frobenius-equivariant. Since \(L_0\) has finite length and
\(F^n(L/L_0)=0\), the first gives \(\LL(L)[\gamma]=0\).
The second therefore gives an injection
\[
 \LL(Y)[\gamma]\hookrightarrow\LL(K'/O')[\gamma]^h.
\]
It remains to treat ordinary Frobenius on \(K'/O'\).

Rename the latter rings \(K=k((t))\), \(O=k[[t]]\). Write
\(x_i\mapsto b_i(t)\in tO\) for the given map \(B\to O\).
Set \(B'=B[[t]]\), acting on \(\mathrm{H}=K/O\) by this map and the
given parameter. The maps at each level give an injection
\[
 \LL_B(\mathrm{H})\lhook\joinrel\longrightarrow
 \mathcal L_{B'}(\mathrm{H}),
\]
since the Frobenius monomial basis of \(B\) extends to that
of \(B'\). Change coordinates to \(z_i=x_i-b_i(t)\). Now
\(\mathrm{H}=\mathrm{H}^1_{(t)}(B'/(z_1,\ldots,z_d))\), so flat Frobenius
pullback gives
\[
 B'\otimes_{B',F_{B'}^e}\mathrm{H}
  \cong (K/O)[z_1,\ldots,z_d]/(z_1^q,\ldots,z_d^q),
 \quad q=p^e,
\]
where the right side denotes truncated polynomials with module
coefficients. The transitions are truncations, as is seen by
sending \(a\otimes v\) to \(a v^q\) on localized representatives.
Taking limits gives \((K/O)[[z]]\), on which \(\gamma\) acts
by multiplication by \(\gamma(b(t)+z)\). Since the map \(B\to O\)
factors through \(C\), we have \(\gamma(b(t))=0\).
Lemma~\ref{lem:series-detection} with \(M=K/O\) proves injectivity.
\end{proof}

\section{Lifting integral classes from the hypersurface}
\label{sec:comparison}

Call a class in the image of \eqref{eq:coefficient} an integral class.
We seek a lift to \(\LL(\mathrm{H}^2_\m(A_0))\) whose image in the
corresponding limit for \(\DD\) vanishes. Here we first prove
divisibility by \(\gamma\) at each level. Since \(F_B^{e*}\) takes
\(C\)-modules to \(B/(\gamma^q)\)-modules, we must control
\(\gamma\)-torsion before reducing modulo \(\gamma\).

\begin{lemma}\label{lem:matrix}
Let \(G\) be an \(R\)-module with \(uG=G\). Write \(C_{F^e}\) for \(C\)
with right \(C\)-action \(c\cdot a=ca^q\) for \(a,c\in C\).
Then \(\Tor_i^C(C_{F^e},G[u])=0\) for \(i>0\), and
\[
 \ker(\gamma:F_B^{e*}(G[u])\to F_B^{e*}(G[u]))
       =\gamma^{q-1} F_B^{e*}(G[u]).
\]
\end{lemma}
\begin{proof}
Put \(P=C_{F^e}\). As a right \(R\)-module, \(P\) is finite
of depth \(d-1\), since a system of parameters of the hypersurface
\(C\) acts by its \(q\)-th powers. Thus \(\pd_R P=1\) by
Auslander--Buchsbaum \cite[Tag~090V]{Stacks}.
The resolution \(0\to R\xrightarrow{u}R\to C\to0\) and \(uG=G\)
give \(\Tor_j^R(C,G)=0\) for \(j\ne1\) and
\(\Tor_1^R(C,G)=G[u]\). Hence the change-of-rings spectral sequence
\[
 E^2_{i,j}=\Tor_i^C(P,\Tor_j^R(C,G))
 \ \Longrightarrow\ \Tor_{i+j}^R(P,G)
\]
is concentrated in the row \(j=1\). Thus
\(\Tor_i^C(P,G[u])\cong\Tor_{i+1}^R(P,G)=0\) for \(i>0\).

Set \(D_q=B/(\gamma^q)\) with right \(C\)-action by \(q\)-th
powers. Multiplication by \(\gamma\) gives an exact sequence
of right \(C\)-modules
\[
 0\to D_q/\gamma^{q-1}D_q\xrightarrow{\gamma}D_q\to P\to0.
\]
Since \(\Tor_1^C(P,G[u])=0\), tensoring with \(G[u]\) preserves
the injection. Under \(D_q\otimes_C G[u]\cong F_B^{e*}(G[u])=:L\)
this is precisely \(L/\gamma^{q-1}L\xrightarrow{\gamma}L\).
Thus \(L[\gamma]=\gamma^{q-1}L\).
\end{proof}

For \(Z=A_0\) or \(\DD\), write
\[
 Z_e=F_B^{e*}Z,\quad
 \overline Z_e=Z_e/\gamma Z_e,\quad
 \mathcal K_e(Z)=[Z_e\xrightarrow{\gamma}Z_e],
\]
where the two columns have degrees \(-1,0\). The transitions
are induced by \(b\otimes t\mapsto b\otimes F(t)\) on both
columns. We call a system pro-zero if each fixed term receives
a zero map from some later term.

\begin{lemma}\label{lem:cone}
The projection \(\mathcal K_e(Z)\to\overline Z_e\) induces, for
every \(i\), isomorphisms
\[
 \varprojlim_e \mathrm{H}^i_\m(\mathcal K_e(Z))
          \ \xrightarrow{\ \sim\ }\ \varprojlim_e \mathrm{H}^i_\m(\overline Z_e).
\]
For \(i=2\) there is, at each level, a natural short exact sequence
\begin{equation}\label{eq:cone}
 0\longrightarrow (F_B^{e*}\mathrm{H}^2_\m(Z))/\gamma
 \longrightarrow \mathrm{H}^2_\m(\mathcal K_e(Z))
 \longrightarrow (F_B^{e*}\mathrm{H}^3_\m(Z))[\gamma]\longrightarrow0.
\end{equation}
\end{lemma}
\begin{proof}
We show term by term that the kernels of multiplication by
\(\gamma\) on \(Z_e\) form a pro-zero system. Write
\(A_0=B/\mathfrak b\). For the source the transitions are
ordinary quotients of \(B/\mathfrak b^{[q]}\). Artin--Rees
\cite[Tag~00IN]{Stacks} for \(\gamma B\subset B\) gives
\((\mathfrak b^l:\gamma)\subseteq\mathfrak b^{l-c}\) for large
\(l\). Cofinality proves the assertion.
For a vertex or edge write \(P\) for its completed absolute
integral closure. If \(u\) is regular on \(P\), use
Lemma~\ref{lem:matrix} with \(G=P[1/u]/P\), since
\(G[u]\cong P/uP\). The kernel at \(pq\) is contained in the
multiple by \(\gamma^{pq-1}\), which maps to zero at \(q\)
because \(pq-1\ge q\). If \(u=0\) on \(P\), then \(P\) is a
perfect domain of characteristic \(p\). The Taylor identification
before imposing \(\gamma\) gives \(P[z]/(z_i^q)_i\) with
ordinary truncations and equation \(\gamma(b+z)\), where
\(b_i\) is the image of \(x_i\). This series is nonzero
by reduction to the closed point. If its order in the \(z_i\)
is \(l\), its annihilator modulo \((z_i^Q)_i\) has order at
least \(Q-l\) by additivity of orders over a domain. It maps
to zero for \(Q-l>d(q-1)\).
To pass to cohomology, use the short exact sequence of complexes
\[
 0\to [Z_e\xrightarrow{\gamma}\gamma Z_e]\to
 \mathcal K_e(Z)\to\overline Z_e\to0.
\]
The first complex contains \(Z_e[\gamma][1]\) as a
quasi-isomorphic subcomplex. Its local cohomology is therefore
pro-zero, since the bounded \v{C}ech complex preserves the
termwise pro-zero property. The long exact sequence shows that
the maps on local cohomology induced by the projection have
pro-zero kernels and cokernels. Both have zero limit, and the
kernels satisfy the Mittag--Leffler condition. Taking limits
first onto the images and then along their inclusions gives
the asserted isomorphisms.

Finally, put \(L_e^i=F_B^{e*}\mathrm{H}^i_\m(Z)\).
Flatness of Frobenius and localization at \(x_j^q\) in the
\v{C}ech complex identify \(L_e^i\) with \(\mathrm{H}^i_\m(Z_e)\).
The two columns give the exact sequence
\[
 L_e^2\xrightarrow{\gamma}L_e^2\longrightarrow
 \mathrm{H}^2_\m(\mathcal K_e(Z))\longrightarrow
 L_e^3\xrightarrow{\gamma}L_e^3.
\]
Taking the cokernel on the left and the kernel on the right
gives \eqref{eq:cone}, naturally in \(Z\) and \(e\).
\end{proof}

\begin{proposition}\label{prop:lift-x}
For every class in the image of \eqref{eq:coefficient} there
is a lift
\[
 x\in\LL(\mathrm{H}^2_\m(A_0))
\]
whose reduction in the left term of \eqref{eq:cone} gives
that class under Lemma~\ref{lem:cone}. For every finite diagram
containing the chosen edges, the image of \(x_e\) in
\(F_B^{e*}\mathrm{H}^2_\m(\DD)\) belongs to
\(\gamma F_B^{e*}\mathrm{H}^2_\m(\DD)\) for each \(e\).
\end{proposition}
\begin{proof}
Fix \(q=p^e\). We first show that the integral class maps to
zero in \(\mathrm{H}^2_\m(\overline{\DD}_e)\).
Replace the vertex and edge rings by their integral Taylor
truncations of total degree less than \(a\), where \(a>d(q-1)\).
Write \([P\to E]\) for the resulting complex. By
\eqref{eq:depth-absolute} and the filtrations, the exact sequence
\[
 0=\mathrm{H}^1_\m(E)\to\mathrm{H}^2_\m([P\to E])
 \to\mathrm{H}^2_\m(P)=0
\]
gives the required vanishing on the integral complex.
If \(J\) has \(\ell\) generators, take
\[
              c\ge\max\{a,\ell(q-1)+1\}.
\]
Then \(I^c\) maps to zero on the integral truncations and
\(J^c\subseteq J^{[q]}\). By Lemma~\ref{lem:taylor-natural} the
map from \(R/I^c\) through the integral complex to the reduced
rectangular complex agrees with the map through \(Y_q\).
Thus the image in the limit of the middle terms of
\eqref{eq:cone} for the diagram is zero.

In the right terms of \eqref{eq:cone} the source class has
image in \(\LL(K_3)[\gamma]\), by flatness at each level
and the definition of \(K_3\) in
Proposition~\ref{prop:diagram-dimension}. This group vanishes
by Lemma~\ref{lem:curve-injectivity}. Indeed, for \(h\gg0\)
the Frobenius-stable submodule \(C\cdot F^h(K_3)\) has dual of
dimension at most one, and \(F^h\) kills the quotient.
By left exactness of inverse limits, the class therefore comes
from the limit of the left terms of \eqref{eq:cone} for \(A_0\).
Put \(L_e=F_B^{e*}\mathrm{H}^2_\m(A_0)\). In
\[
 0\to\gamma L_e\to L_e\to L_e/\gamma L_e\to0
\]
the kernels are Artinian, hence satisfy the Mittag--Leffler
condition. We may thus lift the class to \(x\in\varprojlim_e L_e\).
For every finite diagram containing the chosen edges,
the first part of the proof shows that the original class maps
to zero in the middle term of \eqref{eq:cone} at each level.
By naturality and injectivity of the left arrow, the image of
\(x_e\) in \(F_B^{e*}\mathrm{H}^2_\m(\DD)\) is therefore divisible
by \(\gamma\) for every \(e\). Thus the same lift \(x\) works
for all such enlargements.
\end{proof}

\section{Compatible quotients and Frobenius orbits}
\label{sec:integral-bound}

We now divide the lifted class by \(\gamma\) in the inverse limit.
Fix a diagram as in Proposition~\ref{prop:diagram-dimension}
with all edges of quotient dimension two. Write
\[
 \mathrm{H}=\mathrm{H}^2_\m(A_0),\quad T=\mathrm{H}^2_\m(\DD),\quad
 \iota:\mathrm{H}\longrightarrow T.
\]
Use \(\iota\) also on Frobenius pullbacks and their limits.
For the lift \(x\) of Proposition~\ref{prop:lift-x}, we solve
\(\gamma y=\iota(x)\) compatibly across all levels. Although \(T\)
need not be Artinian, the coefficients of \(y\) generate an
Artinian submodule. By coefficients in \(F_B^{e*}T\) we mean
the \(z_\alpha\) in the unique expansion
\[
                 \sum_{0\le\alpha_i<q}x^\alpha\otimes z_\alpha.
\]

\begin{lemma}\label{lem:artinian-coefficients}
The transition
\((F_B^{(e+1)*}T)[\gamma]\to(F_B^{e*}T)[\gamma]\)
is zero. In particular multiplication by \(\gamma\) on
\(\LL(T)\) is injective.
Suppose that \(x\in\LL(\mathrm{H})\) and \(y\in\LL(T)\) satisfy
\(\gamma y=\iota(x)\).
The \(B\)-span \(W_y\subseteq T\) of the coefficients of all
\(y_e\) is Artinian.
\end{lemma}

\begin{proof}
We first embed \(T\) in a module \(T'\) constructed from
three-dimensional vertices. This dimension allows us to identify
\(T'\) with \(G[u]\) for a module \(G\) satisfying \(uG=G\),
so that Lemma~\ref{lem:matrix} applies.
Retain every vertex with \(u\notin v\) and \(\dim A/v=3\),
and every edge with \(u\notin\mathfrak t\). For a retained
edge each of its original endpoints satisfies \(u\notin v\).
If \(\dim A/v>3\), we replace this endpoint by a three-dimensional
vertex through which the edge map factors. We construct it as
follows. Write \(O\) for the normalization of \(A/v\), which
is finite over \(A/v\) by Lemma~\ref{lem:normalization}(i).
The kernel of the given
map
\[
           (A/v)^+\longrightarrow (A/\mathfrak t)^+
\]
contracts to a prime \(\mathfrak t'\) of \(O\) with
\(\dim O/\mathfrak t'=2\). Choose a prime
\(\mathfrak w'\subsetneq\mathfrak t'\) with
\(\dim O/\mathfrak w'=3\), using catenarity and the dimension
formula for the complete local domain \(O\).
Since \(O\) is normal, going down for \(O\subset (A/v)^+\)
\cite[Tag~00H8]{Stacks} gives a prime over
\(\mathfrak w'\) contained in the specified
kernel. Its contraction \(w\) to \(A\) satisfies
\(\dim A/w=3\) and \(u\notin w\).
The quotient by this prime of \((A/v)^+\) is an absolute
integral closure of \(A/w\), since it is an integral extension
domain in which every monic polynomial splits. Thus the map
on the edge factors through \((A/w)^+\). Use this factorization
and complete \(p\)-adically. Different incidences may use
different copies of a vertex.

Let \(\mathcal U\) be the two-term complex of the resulting
completed vertex and edge rings, before reduction modulo \(u\),
with the same difference maps. The factorization gives a map
of coefficient diagrams \(\DD\to\mathcal U/u\mathcal U\)
compatible with the diagonal maps from \(A/uA\).
We claim that it induces an injection
\begin{equation}\label{eq:bound-injection}
       T\longrightarrow T'=\mathrm{H}^2_\m(\mathcal U/u\mathcal U).
\end{equation}
In either coefficient diagram the vertex rings have
vanishing first local cohomology. Consider first the vertices.
If \(u\in v\), then \(u=0\) on \(P_v\) and \(\dim A/v\ge3\), so
\(\mathrm{H}^i_\m(P_v)=0\) for \(i<3\)
by \eqref{eq:depth-absolute}. If \(u\notin v\), then \(u\) is a
nonzerodivisor on \(P_v\) as noted after \eqref{eq:depth-absolute},
and the coefficient sequence for \(u\) together with
\eqref{eq:depth-absolute} gives
\(\mathrm{H}^i_\m(P_v/uP_v)=0\) for \(i<\dim A/v-1\). This
covers the retained vertices (\(\dim A/v=3\)) and shows that the
omitted vertices with \(\dim A/v\ge4\) have depth at least three;
together with the case \(u\in v\), all omitted vertices have zero
second local cohomology. Likewise an omitted edge has
\(u\in\mathfrak t\), so \(u=0\) on \(E_\alpha\) and
\(\dim A/\mathfrak t\ge2\), whence
\(\mathrm{H}^1_\m(E_\alpha)=0\) by \eqref{eq:depth-absolute}.
Write \(\DD=[P\to E]\) and \(\mathcal U/u\mathcal U=[P'\to E']\).
The comparison gives a commutative diagram with exact rows:
\begin{center} $\xymatrix@C=20pt@R=16pt{
 0\ar[r]& \mathrm{H}^1_\m(E) \ar[d]^\cong\ar[r]& T\ar[d]\ar[r] &\mathrm{H}^2_\m(P)\ar@{^{(}->}[d]\\
0\ar[r]& \mathrm{H}^1_\m(E') \ar[r]& T'\ar[r] &\mathrm{H}^2_\m(P').}$
\end{center}
The retained edges are unchanged and the omitted edges contribute
nothing to \(\mathrm{H}^1_\m\), so the left vertical map is an
isomorphism. Projection onto the retained vertices splits the right
vertical map since the omitted vertices contribute nothing to
\(\mathrm{H}^2_\m\). Exactness now gives the Frobenius-equivariant
injection \eqref{eq:bound-injection}.

If no vertices remain, \(T=0\) and there is nothing to prove.
Otherwise let \(A'\) be the quotient of \(A\) by the intersection
of the primes indexing the new diagram, including those retained
from the original one. Then \(\dim A'=3\), multiplication by
\(u\) on \(A'\) is injective, and the diagonal map
\(A\to\mathcal U\) factors through \(A'\). Set
\[
 G=\mathrm{H}^3_\m(\mathcal U),\quad
 Z=\operatorname{im}\bigl(\mathrm{H}^3_\m(A')\longrightarrow G\bigr).
\]
The depth bounds at the vertices and edges give
\(\mathrm{H}^2_\m(\mathcal U)=0\). Modulo \(u\), support at the
vertices and edges is computed by two parameters and one parameter,
respectively, so \(\mathrm{H}^3_\m(\mathcal U/u\mathcal U)=0\).
Since \(u\) acts injectively on each term of \(\mathcal U\),
the coefficient sequence therefore gives
\[
 0\longrightarrow T'\longrightarrow G\xrightarrow{u}G\longrightarrow0.
\]
Thus \(T'\cong G[u]\) and \(uG=G\).
Since \(\mathrm{H}^3_\m(A'/uA')=0\), multiplication by \(u\)
is surjective on \(\mathrm{H}^3_\m(A')\) and hence on \(Z\).
Applying the snake lemma to multiplication by \(u\) on
\(0\to Z\to G\to G/Z\to0\) gives the exact sequence
\begin{equation}\label{eq:bound-exact}
 0\longrightarrow Z[u]\longrightarrow T'
       \longrightarrow (G/Z)[u]\longrightarrow0.
\end{equation}
The submodule \(Z[u]\) is Artinian, since \(Z\)
is a quotient of \(\mathrm{H}^3_\m(A')\). Naturality of the connecting
homomorphisms for \(A'\to\mathcal U\) puts the image of
\(\mathrm{H}\to \mathrm{H}^2_\m(A'/uA')\to T'\) in \(Z[u]\).

We treat both assertions at once. For \(Z_0=0\) or \(Z\), let
\(v\in F_B^{(e+1)*}T'\) satisfy \(\gamma v\in F_B^{(e+1)*}(Z_0[u])\).
By \eqref{eq:bound-exact} and flatness, its image in
\(F_B^{(e+1)*}((G/Z_0)[u])\) is killed by \(\gamma\).
Since \(u(G/Z_0)=G/Z_0\), Lemma~\ref{lem:matrix} gives
\[
 v\in F_B^{(e+1)*}(Z_0[u])+\gamma^{pq-1}F_B^{(e+1)*}T'.
\]
The transition \(\tau_e\) on \(T'\) kills the second summand,
since \(pq-1\ge q\) and \(\gamma^q F_B^{e*}T'=0\). Thus
\[
 \tau_e(v)\in F_B^{e*}\bigl(B F(Z_0[u])\bigr).
\]
For \(Z_0=0\) this proves the first assertion for \(T'\), hence
for \(T\) by \eqref{eq:bound-injection} and flatness.

For \(Z_0=Z\) take \(v=y_{e+1}\), viewed in \(F_B^{(e+1)*}T'\).
The hypothesis holds since \(\gamma y=\iota(x)\) and the image
of \(\mathrm{H}\) in \(T'\) lies in \(Z[u]\). Consequently
\(y_e\in F_B^{e*}(B F(Z[u]))\).
The construction of \(y_e\) uses Frobenius on \(T'\) only. In particular
\eqref{eq:bound-exact} need not be a sequence of Frobenius
modules. The module \(B F(Z[u])\) is Artinian, being an image of
\(F_B^*(Z[u])\). The monomial bases show that every coefficient
of every \(y_e\) belongs to this one Artinian submodule of
\(T'\). Hence \(W_y\) is Artinian.
\end{proof}

\begin{corollary}\label{cor:compatible-division}
For the lift \(x\) in Proposition~\ref{prop:lift-x} there is a
unique \(y\in\LL(T)\) with \(\gamma y=\iota(x)\). Enlarging the
diagram by edges of quotient dimension two gives a solution
that projects to \(y\).
\end{corollary}
\begin{proof}
By Proposition~\ref{prop:lift-x}, choose \(v_e\) with
\(\gamma v_e=\iota(x_e)\). Write \(\tau_e\) for the transition
from level \(e+1\) to \(e\) and put \(y_e=\tau_e(v_{e+1})\).
Then
\[
 \gamma y_e=\tau_e\iota(x_{e+1})=\iota(x_e),\quad
 \tau_e(y_{e+1})-y_e=\tau_e(y_{e+1}-v_{e+1})=0,
\]
since \(\tau_e\) kills the kernel of \(\gamma\) by
Lemma~\ref{lem:artinian-coefficients}. The same lemma gives
uniqueness, so the solution on any enlarged diagram projects to \(y\).
\end{proof}

For descent we use \(W_y\subseteq BF(W_y)\) to control \(W_y\)
by finitely many Frobenius orbits.

\begin{proposition}\label{prop:integral-bound}
With \(x,y,W_y\) as in Lemma~\ref{lem:artinian-coefficients},
there is a finite-length submodule \(W_{y,0}\subseteq W_y\) such that
\[
                  W_y\subseteq\sum_{j\geq0} B F^j(W_{y,0}).
\]
One can take \(W_{y,0}\) generated by finitely many of the coefficients.
\end{proposition}

\begin{proof}
Although \(W_y\) need not be Frobenius-stable, compatibility gives
\[
              W_y\subseteq W_y'=B F(W_y)\subseteq T.
\]
The coefficient with index \(\alpha\) at level \(e\)
is the sum of \(x^\beta F(z_{\alpha+q\beta})\) over
\(0\leq\beta_i<p\), with \(z_{\alpha+q\beta}\) taken at
level \(e+1\); this is expansion in the monomial basis of
\(B\) over \(B^p\). Put \(\Lambda=\mathbb{D}_B(W_y)\), \(\Lambda'=\mathbb{D}_B(W_y')\).
These modules are finite, and duality gives maps
\[
 \Lambda'\twoheadrightarrow \Lambda,\quad \Lambda'\lhook\joinrel\longrightarrow
 F_B^*\Lambda,
\]
the latter dual to \(F_B^*W_y\twoheadrightarrow W_y'\).
Here \(\mathbb{D}_B(F_B^*W_y)\simeq F_B^*\mathbb{D}_B(W_y)\) naturally. Indeed
\(F_B^*E_B(k)\simeq E_B(k)\) by the top local cohomology
description, and finite freeness of Frobenius gives the base
change isomorphism for Hom, even for an infinite presentation,
since this tensor functor commutes with products.
Choose an Artin--Rees constant \(c\) for \(\Lambda'\subseteq F_B^*\Lambda\)
\cite[Tag~00IN]{Stacks} and \(a\) with \((p-1)a>c\). Put
\[
 W_{y,0}=0:_{W_y}\mathfrak m_B^a,\quad U=\sum_{j\geq0} B F^j(W_{y,0}).
\]
Let \(\overline{W_y},\overline{W_y'}\) denote the images of
\(W_y,W_y'\) in \(T/U\), and let their duals be
\(\overline \Lambda\subseteq \Lambda\), \(\overline{\Lambda'}\subseteq \Lambda'\).
Then \(\overline \Lambda\subseteq\mathfrak m_B^a\Lambda\) by Matlis duality.
We have \(\overline{W_y}\subseteq\overline{W_y'}\), and
\(F(U)\subseteq U\) gives a surjection
\(F_B^*\overline{W_y}\twoheadrightarrow\overline{W_y'}\).
Dualizing restricts the two maps above to
\[
  \overline{\Lambda'}\twoheadrightarrow\overline\Lambda,\quad
  \overline{\Lambda'}\lhook\joinrel\longrightarrow F_B^*\overline\Lambda.
\]
Suppose \(\overline\Lambda\ne0\). By Krull's intersection theorem
\cite[Tag~00IP]{Stacks}, there is a largest \(b\ge a\) such that
\(\overline\Lambda\subseteq\mathfrak m_B^b\Lambda\).
Frobenius pullback raises the order of the coefficients by a factor
of at least \(p\). Hence Artin--Rees gives
\[
 \overline{\Lambda'}\subseteq
 \Lambda'\cap\mathfrak m_B^{pb}F_B^*\Lambda
 \subseteq\mathfrak m_B^{pb-c}\Lambda'.
\]
The surjection onto \(\overline\Lambda\) now gives
\(\overline\Lambda\subseteq\mathfrak m_B^{pb-c}\Lambda\),
contradicting maximality since \(pb-c>b\).
Thus \(W_y\subseteq U\). Since \(W_{y,0}\) has finite length,
we may enlarge it to the span of finitely many coefficients of \(y\).
This span still has finite length since each coefficient is killed
by a power of \(\mathfrak m_B\).
\end{proof}

\section{Descent to the comparison kernel in degree two}
\label{sec:generic-descent}

We now show that the compatible solution \(y\) of
Corollary~\ref{cor:compatible-division} has the form \(y=\iota(z)\)
for some \(z\in\LL(\mathrm{H})\). Then \(x-\gamma z\) lies in
\(\LL(K_2)\) and represents the same integral class as \(x\).

Set \(Q=T/\iota(\mathrm{H})\). Since \(\gamma y=\iota(x)\),
the image of \(y\) in \(\LL(Q)\) is killed by \(\gamma\).
To prove that it vanishes, we find a submodule of \(Q\) to which
Lemma~\ref{lem:curve-injectivity} applies. Write
\(\pi_v:T\to\mathrm{H}^2_\m(P_v/uP_v)\) for the vertex projection.

\begin{proposition}\label{prop:generic-descent}
Let \(t_1,\ldots,t_\ell\in T\). Suppose that for every prime
\(\mathfrak r\supseteq (u)\) of \(A\) with
\(\dim A/\mathfrak r=2\) and every pair of maps over \(A\)
\[
 (A/v)^+\longrightarrow (A/\mathfrak r)^+
                 \longleftarrow (A/w)^+,
\]
the images of \(\pi_v(t_j)\) and \(\pi_w(t_j)\) in
\(\mathrm{H}^2_\m((A/\mathfrak r)^+)\) agree for all \(j\).
The vertices \(v,w\) may coincide. Let \(Z\subseteq Q\) be the
\(C\)-span of the images of all \(F^e(t_j)\), \(e\geq0\).
Then \(Z\) is Artinian and for some \(h\)
\[
           \dim \mathbb{D}_R\bigl(C\cdot F^h(Z)\bigr)\leq1.
\]
In particular multiplication by \(\gamma\) on \(\LL(Z)\)
is injective.
\end{proposition}

\begin{proof}
First descend the given classes to a diagram of finite
\(A_0\)-algebras
\[
 \DD_0=\left[\bigoplus_v V_v
               \longrightarrow\bigoplus_\alpha \mathcal W_\alpha\right]
               \subseteq\DD.
\]
We retain the nilpotents. This is possible by integrality of
the vertex and edge rings over \(A_0\) and commutation of
\v{C}ech cohomology with filtered unions.
Choose lifts \(s_j\in \mathrm{H}^2_\m(\DD_0)\) of \(t_j\).
The map \(\coprod_v\Spec V_v\to\Spec A_0\) is surjective,
by lying over on each component before taking finite subalgebras.
The dual of \(\mathrm{H}^2_\m(\DD_0)\) is finite of dimension
at most two. Indeed, by local duality \cite[Tag~0AAK]{Stacks} it is
\(\Ext_B^{d-2}(\DD_0,B)\).
At a prime of quotient dimension \(j\), local duality after
localization and completion uses local cohomology in degree
\(2-j\), which vanishes for \(j>2\).
There are therefore only finitely many primes of quotient
dimension two in the support of this dual. Fix one of them,
\(\mathfrak r\), and write \(\kappa\) for its residue field.
Consider all maps \(V_v\to\overline\kappa\) over \(A_0\), for every
vertex. Taken together, these form a finite nonempty set,
since the fibre rings are finite-dimensional \(\kappa\)-algebras
and at least one is nonzero. Each map extends
to a map from \(P_v/uP_v\) to \(\overline\kappa\) by lying over
and extension of embeddings of residue fields. Its image lies
in the integral closure \(L=(A/\mathfrak r)^+\) of
\(A/\mathfrak r\) in \(\overline\kappa\). Composing with \((A/v)^+\to P_v/uP_v\)
gives a surjection onto \(L\) by the observation following
\eqref{eq:paired-extensions}. Thus the hypothesis applies to
any two maps in this collection. For each pair \(b\) choose
a finite \(A/\mathfrak r\)-subalgebra \(U_b\) of \(L\)
containing both images of the finite vertex rings. Enlarge it
so that the images of the vertex projections of each \(s_j\)
agree in \(\mathrm{H}^2_\m(U_b)\). This is possible by the equality in
\(\mathrm{H}^2_\m(L)\) and passage to a filtered union.
Make these choices at each of the finitely many primes in
question. Put \(U=\bigoplus_b U_b\), viewed as a complex in
degree zero. The differences of the two maps for each \(b\)
give a map of complexes \(\DD_0\to U\). In the sequence
\[
                 A_0\longrightarrow\DD_0\longrightarrow U
\]
the composite is zero. Let \(J_0\) be the middle homology
after applying \(\mathrm{H}^2_\m(-)\). All the \(s_j\) map to zero in
\(\mathrm{H}^2_\m(U)\), and the maps commute with Frobenius. Thus \(Z\)
is contained in the image of the Artinian module \(J_0\) in \(Q\).
In particular \(Z\) is Artinian.
Since \(J_0\) is a subquotient of \(\mathrm{H}^2_\m(\DD_0)\),
exactness of Matlis duality gives
\[
 \operatorname{Supp}_B\mathbb{D}_B(J_0)
 \subseteq\operatorname{Supp}_B\mathbb{D}_B(\mathrm{H}^2_\m(\DD_0)).
\]
By Lemma~\ref{lem:localtest}, at each of the chosen primes
\(\mathfrak r\) we have to kill by an iterate of Frobenius
the kernel of
\[
 \mathrm{H}^0_{\mathfrak r}((\DD_0)_{\mathfrak r})
     \longrightarrow \bigoplus_b \mathrm{H}^0_{\mathfrak r}((U_b)_{\mathfrak r})
\]
modulo the image of \(\mathrm{H}^0_{\mathfrak r}((A_0)_{\mathfrak r})\).
Only the \(U_b\) chosen at \(\mathfrak r\) survive localization,
since distinct primes of quotient dimension two are incomparable.
Each surviving ring is a finite extension field of \(\kappa\).
An element of the kernel is a tuple
\(y=(y_v)_v\) in \(\prod_v(V_v)_{\mathfrak r}\), killed by
a power of \(\mathfrak r\), satisfying the original edge equations.
By the additional pairs, its values at all geometric points
over \(\mathfrak r\) are the same element \(c\in\overline\kappa\).
If \((A_0)_{\mathfrak r}\) has positive dimension, some prime
strictly below its closed point lifts to a prime of one of the
vertex rings. At this prime the corresponding \(y_v\) vanishes,
since it is \(\mathfrak r\)-power torsion. Specializing to a
closed point gives \(c=0\). The tuple now vanishes at every
prime, so it lies in the nilradical of the finite product, killed
by a fixed Frobenius power.
If \((A_0)_{\mathfrak r}\) has dimension zero, the vertex rings
there are Artinian. All conjugates of \(c\) over \(\kappa\) occur as
values of the tuple, so \(c\) is purely inseparable over \(\kappa\).
A single power \(p^a\) puts all such values in \(\kappa\), since
the finitely many residue extensions are finite. Lift
\(c^{p^a}\) to \((A_0)_{\mathfrak r}\). This local ring equals
its zeroth local cohomology. Subtracting the diagonal lift from
\(y^{p^a}\) leaves a tuple in the nilradical. A further fixed
Frobenius power kills it. In either case the bound is independent
of the tuple.
Choose \(h\) large enough to work at all the primes in
question. By Lemma~\ref{lem:localtest} the dual of \(C\cdot F^hJ_0\)
has dimension at most one. The same holds for the dual of its
image in \(Q\), and hence for the dual of \(C\cdot F^h Z\).

The submodule \(C\cdot F^h(Z)\) is Frobenius-stable and Artinian,
and \(F^h\) kills the quotient. Lemma~\ref{lem:curve-injectivity}
therefore gives injectivity of \(\gamma\) on \(\LL(Z)\).
\end{proof}

\begin{corollary}\label{cor:kernel-lift}
For the diagram of Proposition~\ref{prop:diagram-dimension} with
all edges of quotient dimension two, every integral class lies
in the image of
\[
 \LL(K_2)\longrightarrow\LL(\mathrm{H})
 \longrightarrow\varprojlim_e\mathrm{H}^2_\m(Y_{p^e}),
 \quad K_2=\ker(\iota:\mathrm{H}\to T).
\]
\end{corollary}
\begin{proof}
Choose \(x\) as in Proposition~\ref{prop:lift-x} and let \(y\)
be the compatible quotient of Corollary~\ref{cor:compatible-division}.
For each prime \(\mathfrak r\supseteq(u)\) with \(\dim A/\mathfrak r=2\),
adjoin any edge as in Proposition~\ref{prop:generic-descent}.
The solution on the enlarged diagram projects to \(y\).
Exactness for the two-term complex gives agreement on the new
edge. Comparing coefficients in the monomial basis shows that
each coefficient of \(y_e\) satisfies the hypothesis of
Proposition~\ref{prop:generic-descent}.

Let \(\bar y\) denote the image of \(y\) in \(\LL(Q)\).
By Proposition~\ref{prop:integral-bound}, finitely many coefficients
generate under Frobenius a module containing all the others.
Their images in \(Q\) generate a submodule \(Z\) as in
Proposition~\ref{prop:generic-descent}. Flatness of Frobenius
identifies each \(F_B^{e*}Z\) with a submodule of \(F_B^{e*}Q\).
Thus \(\bar y\in\LL(Z)\), and
\[
 \gamma y=\iota(x)\quad\Longrightarrow\quad
 \bar y\in\LL(Z)[\gamma]=0.
\]
Since \(K_2\), \(\mathrm{H}\) and \(\iota(\mathrm{H})\) are Artinian,
\(\LL\) is exact on their short exact sequence by the proof of
Lemma~\ref{lem:curve-injectivity}. Combining this with left exactness
on \(0\to\iota(\mathrm{H})\to T\to Q\to0\) gives
\[
 0\to\LL(K_2)\to\LL(\mathrm{H})\xrightarrow{\iota}
 \LL(T)\to\LL(Q).
\]
Thus \(y=\iota(z)\) for some \(z\in\LL(\mathrm{H})\). Since
\(\iota(x-\gamma z)=0\), the lift \(x-\gamma z\in\LL(K_2)\)
represents the same integral class as \(x\).
\end{proof}

\section{Frobenius-fixed classes and Artin--Schreier torsors}\label{sec:fixed}

By Corollary~\ref{cor:kernel-lift}, integral classes come from
\(\LL(K_2)\). We describe its image using torsors that are trivial
on each vertex. Choosing sections there will let us compare
Frobenius-fixed classes by taking differences along branches.
Keep the diagram of that corollary and put \(D=(A_0)_{\mathrm{red}}\).
An \(\F_p\)-torsor on \(U(A_0)\) lifts to \(U(Y_q)\) for
every \(q\), uniquely up to unique isomorphism respecting the
identification on \(U(A_0)\) \cite[Tag~04DZ]{Stacks}.
Extending the structure group by \(\F_p\to\mathcal O\) gives a
class in \(\varprojlim_e \mathrm{H}^2_\m(Y_{p^e})\), the additive
class of the torsor.

\begin{theorem}\label{thm:fixed}
The image of \(\LL(K_2)\) in
\(\varprojlim_e\mathrm{H}^2_\m(Y_{p^e})\) is spanned over \(C\)
by the additive lifts of
finitely many \(\F_p\)-torsors \(\mathcal T_1,\ldots,\mathcal T_r\)
on \(U(A_0)\), trivial on every \(U(P_v/uP_v)\).
Their additive classes \(w_i\in \mathrm{H}\) are fixed by Frobenius.
These classes are independent modulo \(\m W\), where \(W=\sum_i Cw_i\),
and their images in \(\mathrm{H}^2_\m(D)\) are linearly independent over \(k\).
\end{theorem}

\begin{proof}
By Proposition~\ref{prop:diagram-dimension}, \(C\cdot F^h(K_2)\)
has finite length for \(h\gg0\). Since \(k\) is perfect, the
images \(F^h(K_2)\) form a descending chain of \(k\)-spaces
of eventually finite dimension. Write \(V_{\mathrm{st}}\) for their stable
value and put \(W=CV_{\mathrm{st}}\). Frobenius is bijective on \(V_{\mathrm{st}}\), whereas
\(F^a(\m W)\subseteq\m^{p^a}W=0\) for \(a\gg0\). Hence
\[
 V_{\mathrm{st}}\cap\m W=0,\quad V_{\mathrm{st}}\xrightarrow{\ \sim\ }W/\m W.
\]
Choose a Frobenius-fixed basis \(w_1,\ldots,w_r\) of \(V_{\mathrm{st}}\) by
the fixed-vector argument in Lemma~\ref{lem:semilinear-dvr}.
Since \(K_2/W\) and \(\m W\) are Frobenius-nilpotent, exactness
on Artinian Frobenius modules gives
\[
 \LL(K_2)\cong\LL(W)\cong\LL(W/\m W)\cong B^r,
\]
where the last isomorphism uses the finite-length calculation in
Lemma~\ref{lem:curve-injectivity} with basis \((1\otimes w_i)_e\).

Let \(v_i\) be the image of \(w_i\) in \(\mathrm{H}^2_\m(D)\).
Choose \(a\) so that \(F^a\) on \(A_0\) factors through \(D\).
Applying the map induced by \(D\to A_0\) in this factorization
to a relation over \(k\) gives
\[
 \sum_i c_i v_i=0
 \ \Longrightarrow\ \sum_i c_i^{p^a}F^a(w_i)
 =\sum_i c_i^{p^a}w_i=0
 \ \Longrightarrow\ c_i=0\ \text{for all }i.
\]
The Artin--Schreier sequence on \(U(A_0)\)
\cite[Tag~0A3J]{Stacks} gives an
\(\F_p\)-torsor \(\mathcal T_i\) with additive class \(w_i\), since
\[
 \mathrm{H}^1_{\mathrm{\acute et}}(U(A_0),\mathcal O)
  = \mathrm{H}^1(U(A_0),\mathcal O)=\mathrm{H}^2_\m(A_0)
\]
by \cite[Tag~03P2]{Stacks} and the exact sequence
for cohomology with support.
Its restriction to \(U(D)\) has class \(v_i\).
The map \(A_0\to Y_q\) in the right tensor factor sends
\(a\) to the \(q\)-th power of any lift. On reductions it is
absolute Frobenius to the power \(e\). Pullback under this
map therefore gives the unique lift of the torsor to
\(U(Y_q)\), up to the specified identification on the reduction.
Here we use invariance under nilpotent thickenings
\cite[Tag~04DZ]{Stacks} and the fact that the
relative Frobenius of an \'etale morphism is an isomorphism
\cite[Tag~0EBS]{Stacks}. On \v{C}ech representatives the induced class is
precisely the image of \(1\otimes w_i\). Multiples by \(B\)
act through \(C\) in the target.
On every \(U(P_v/uP_v)\) the structure-sheaf class vanishes by
the definition of \(K_2\). The global functions on this open are
\(P_v/uP_v\) by \eqref{eq:depth-absolute} and the coefficient
sequence when \(u\) is regular, and directly by
\eqref{eq:depth-absolute} when \(u=0\) on \(P_v\). The map
\(F-1\) on this ring is onto since every monic polynomial
splits before taking the quotient of \((A/v)^+\). Exactness of
Artin--Schreier gives the required triviality.
\end{proof}

\section{Recovery of coefficients by linear forms}\label{sec:detection}

Write \(X_q=U(Y_q)\), so \(X_1=U(A_0)\). Let
\(\mathcal T_{i,q}\) be the lift to \(X_q\) of the torsor
\(\mathcal T_i\) in Theorem~\ref{thm:fixed}, and denote by
\[
       g_i\in\varprojlim_e \mathrm{H}^1(X_{p^e},\mathcal O)
\]
the resulting additive class. Its first coordinate is \(w_i\).
Write \(v_i\) for the image of \(w_i\) in \(\mathrm{H}^2_\m(D)\).
By Corollary~\ref{cor:kernel-lift} and Theorem~\ref{thm:fixed},
each integral class is a sum \(\sum_i a_i g_i\) with \(a_i\in C\).
To apply Lemma~\ref{lem:prime-reduction}, we recover these
coefficients by reducing \(R\)-linear forms on \(N\) modulo \(u\).

\begin{proposition}\label{prop:detect-integral}
There exist \(R\)-linear forms \(\Psi_1,\ldots,\Psi_r:N\to R\)
commuting with \(V\)-derivations and a matrix
\(\Delta\in\operatorname{GL}_r(\F_p)\) such that, if \(n\in N\)
maps to \(\sum_i a_i g_i\) under reduction and \eqref{eq:coefficient},
then
\[
                   (\Psi_j(n)\bmod u)_j=\Delta(a_i)_i .
\]
In particular \(N/uN\to C^r\) is injective, and the classes
\(g_1,\ldots,g_r\) are \(C\)-linearly independent.
\end{proposition}

Differences of torsor sections along branches give the rows of
\(\Delta\). Normalizing along a spanning forest removes the ambiguity
in the choice of sections. We then compare trivializations on Taylor
thickenings to construct the corresponding \(R\)-linear forms.

On a one-dimensional branch a section on the punctured spectrum
need not extend across the closed point. The next lemma lets us
compare sections that already extend at every order.

\begin{lemma}\label{lem:branch-separation}
Let \(L=(A/\mathfrak s)^+\), where \(u\in\mathfrak s\)
and \(\dim A/\mathfrak s\geq1\). Write \(b_i\) for the image
of \(x_i\) in \(A/\mathfrak s\) and put
\[
 \varphi=\gamma(b+z),\quad
 L_q=L[z_1,\ldots,z_d]/(z_1^q,\ldots,z_d^q,\varphi).
\]
Here \(x_i\) acts by \(b_i+z_i\). The map
\(
 \varprojlim_q L_q\longrightarrow
 \varprojlim_q\Gamma(U(L_q),\mathcal O)
\)
is injective.
\end{lemma}

\begin{proof}
We first prove divisibility over the fraction field.
Lift an element of the kernel to \(a\in L[[z_1,\ldots,z_d]]\).
Such a lift exists since the ideals generated by \(\varphi\) in the
truncated polynomial rings map onto one another. For every
nonzero \(t\) in the maximal ideal of \(A/\mathfrak s\), the
element \(a\) belongs to \((\varphi)\) modulo \((z_i^q)_i\) over
\(L[1/t]\): modulo the nilpotent variables the
structural and coefficient actions of \(t\) agree. Thus
\[
                   a=\varphi c_t\quad\text{in }L[1/t][[z_1,\ldots,z_d]].
\]
Indeed, put \(S=L[1/t][[z_1,\ldots,z_d]]\). As in the proof of
Lemma~\ref{lem:cone}, the kernels of multiplication by \(\varphi\)
on \(S/(z_i^q)_i\) are pro-zero. If \(l\) is the order of
\(\varphi\), the transition from \(Q\) to \(q\) kills the kernel
when \(Q-l>d(q-1)\). Here \(\varphi\ne0\) since it reduces to
\(\gamma(z)\) at the closed point of \(L\). The Mittag--Leffler
condition on these kernels therefore lifts the compatible images
of \(a\) to a quotient \(c_t\in S\). All such quotients agree in
\(\operatorname{Frac}(L)[[z_1,\ldots,z_d]]\) by cancellation.
Denote the common quotient by \(c\).

If \(\dim A/\mathfrak s\geq2\), then \(A/\mathfrak s\) has
characteristic \(p\), since \(u\in\mathfrak s\) and \(u\mid p\).
Take the first two members \(t,t'\) of a system of parameters.
They form a regular sequence on \(L\) by Cohen--Macaulayness of
absolute integral closures in positive characteristic
\cite[Theorem~1.1]{HH}. Hence
\(L[1/t]\cap L[1/t']=L\), so the common quotient belongs to
\(L[[z_1,\ldots,z_d]]\).

If \(\dim A/\mathfrak s=1\), its normalization is a complete
discrete valuation ring \(O=k[[t]]\) by
Lemma~\ref{lem:normalization}(i). We have \(O\subseteq L\),
\(b_i\in tO\) and \(\gamma(b)=0\) since \(u\in\mathfrak s\).
Put \(M=\operatorname{Frac}(L)/L\). In the exact sequence
\[
 0\to L[[z]]\to\operatorname{Frac}(L)[[z]]
 \to M[[z]]\to0,
\]
the image \(\bar c\) of \(c\) satisfies
\(\varphi\bar c=\bar a=0\). Lemma~\ref{lem:series-detection}
gives \(\bar c=0\), so \(c\in L[[z]]\) also in this case.
Thus \(a\in(\varphi)L[[z]]\), as required.
\end{proof}

The finite diagram of Section~\ref{sec:diagram} controls the
comparison kernels. To distinguish the torsors, we keep the same
vertices and use all edges \eqref{eq:paired-extensions} of quotient
dimension at least two, together with all their branches.
An edge \(\alpha:v\to w\) has a prime \(\mathfrak t\) and
a ring \(E_\alpha=\widehat{(A/\mathfrak t)^+}^{\,p}\).
A branch of this edge
is an \(A\)-map \(\lambda:E_\alpha\to L=(A/\mathfrak s)^+\)
as in Lemma~\ref{lem:branch-separation}, with
\(\mathfrak s\supseteq\mathfrak t+(u)\).
Every edge has a branch by the principal ideal theorem and lying
over \cite[Tags~00KV and~00GQ]{Stacks}.
To construct the maps, quotient each absolute integral closure by
a prime over the specified prime and embed the resulting fraction
field in the chosen algebraic closure. Maps to characteristic \(p\)
factor through reduction modulo \(p\), unchanged by \(p\)-adic completion.

Choose a section of each \(\mathcal T_i\) on every
\(U(P_v/uP_v)\). Along an edge and a branch the difference of
the two sections, terminal minus initial, is a constant
\(c_{\alpha,\lambda,i}\in\F_p\), because \(U(L)\) is a nonempty
open subset of the spectrum of a domain. Choose a spanning forest
and one branch on each forest edge. Add constants at the vertices
to make all these chosen differences zero.

\begin{lemma}\label{lem:edge-descent}
The rows \((c_{\alpha,\lambda,i})_{1\leq i\leq r}\), over all
edges and branches after this normalization, span \(\F_p^r\).
\end{lemma}

\begin{proof}
A vector in their common kernel gives an \(\F_p\)-linear
combination of the torsors with chosen sections agreeing on every
branch. We show that these sections descend to \(X_1\).
First descend each section to \(U(B_v/uB_v)\), where \(B_v\)
is some finite \(A/v\)-subalgebra of \((A/v)^+\).
Indeed \(P_v/uP_v=\varinjlim_{B_v}B_v/uB_v\), though the
transition maps need not be injective. On the finite cover by
the principal opens of the \(x_i\), a section of a finite
\'etale scheme is given by finitely many elements satisfying
finitely many equations. These equations and the agreements
on the overlaps hold at a common finite stage.

We claim that
their values agree at any two geometric points over the same
geometric point \(\bar x\) of \(X_1\). Denote its underlying
prime of \(A\) by \(\mathfrak r\) and take its field
\(\Omega\) algebraically closed.
Suppose the map \(B_v\otimes_A B_w\to\Omega\)
of this pair factors through a prime quotient with contraction
\(\mathfrak t\) to \(A\) satisfying \(\dim A/\mathfrak t\geq2\).
Embed the prime quotient into \((A/\mathfrak t)^+\).
The two maps from the finite subalgebras extend to the absolute
integral closures by lying over and extension of field embeddings.
The map to \(\Omega\) extends to \((A/\mathfrak t)^+\) in the
same way. Its image is integral over \(A/\mathfrak r\) and lies
in an absolute integral closure of that domain in \(\Omega\).
This gives an edge and a branch through which the given pair
factors, proving equality. If \(\dim A/\mathfrak r\geq2\),
the kernel of the pair itself suffices.

It remains to treat \(\dim A/\mathfrak r=1\). Let
\(H_{\mathfrak r}=A_{\mathfrak r}^{\rm sh}\) be the strict henselization
determined by \(\bar x\). Its punctured spectrum is connected by
Lemma~\ref{lem:normalization}(ii), since \(\depthop A_{\mathfrak r}\geq
\depthop A-1\geq2\). Decompose each
\(B_v\otimes_A H_{\mathfrak r}\) into its finite local factors \(S_j\).
Their closed points correspond to the geometric lifts of
\(\bar x\), since the residue extensions are purely inseparable.
Their images in \(\Spec H_{\mathfrak r}\) are closed and cover it.
Each meets the punctured spectrum: \(B_v\to S_j\)
is flat, and the closed point contracts to a nonminimal prime
of \(B_v\), so going down applies \cite[Tag~00HS]{Stacks}.
A prime strictly below
the closed point cannot lie over the closed point of \(H_{\mathfrak r}\)
by finiteness.
Join two factors if their images meet on the punctured spectrum.
This graph is connected, by the last assertion of
Lemma~\ref{lem:normalization}(ii) applied to these closed images.
For neighbors choose a prime in that
intersection. There is a prime of \(S_j\otimes_{H_{\mathfrak r}} S_l\) over it.
Put \(\kappa=H_{\mathfrak r}/\mathfrak rH_{\mathfrak r}\) and
let \(\kappa_j,\kappa_l\) be the residue fields of the two factors.
The closed fibre of \(S_j\otimes_{H_{\mathfrak r}} S_l\) surjects
onto \(\kappa_j\otimes_\kappa\kappa_l\) with nilpotent kernel.
Since both extensions are finite purely inseparable, some fixed
\(p\)-power sends every element of this tensor product into
\(\kappa\). Thus each element is either nilpotent or a unit.
The closed fibre is local, so the finite algebra over
\(H_{\mathfrak r}\) is local as well. The chosen prime therefore
specializes to the point of the given pair. Its contraction to
\(B_v\otimes_A B_w\) is contained in
the kernel of the pair and lies over a prime strictly below
\(\mathfrak r\), since \(\mathfrak r H_{\mathfrak r}\) is the maximal ideal
of \(H_{\mathfrak r}\). The previous argument gives equality for neighbors
and then for all the geometric lifts.

The disjoint union of the \(U(B_v/uB_v)\) is finite surjective
over \(X_1\). The image of its section in the torsor is closed
and meets each geometric fibre in exactly one point. Its other
translates cover the complement, which is therefore closed too.
Give the image its open subscheme structure in the torsor.
As an open and closed subscheme it is finite \'etale over \(X_1\)
and has degree one on every geometric fibre. It is therefore
isomorphic to \(X_1\), even if \(X_1\) is nonreduced, since a
finite \'etale morphism of degree one is an isomorphism.
The torsor has a section. Restricting to \(U(D)\), we see that
the corresponding combination of the \(v_i\) is zero. Their
independence proves the lemma.
\end{proof}

The same spanning forest removes the ambiguity in the choice
of sections over the integral Taylor rings.

\begin{lemma}\label{lem:integral-forms}
For each edge \(\alpha\), the augmented difference of sections
on the integral Taylor rings, normalized to vanish on the forest,
defines an \(R\)-linear map \(\Psi_\alpha:N\to R\) independent
of the choices of representatives and sections. Each
\(\Psi_\alpha\) commutes with \(V\)-derivations of \(R\).
\end{lemma}
\begin{proof}
By \eqref{eq:depth-absolute} and the filtrations of the Taylor rings,
\[
 \begin{aligned}
 \mathrm{H}^j_\m(M_{[a]}(P_v))&=0 &&(j<3),\quad
 \mathrm{H}^j_\m(M_{[a]}(E_\alpha))&=0 &&(j<2).
 \end{aligned}
\]
Thus, before reduction modulo \(u\), regular functions on each
punctured edge extend uniquely.
Represent \(n\in N\) by compatible additive torsors on
\(U(R/I^b)\). Explicitly, on the cover by the principal opens
of the parameters \(x_i\), one can choose compatible \v{C}ech
one-cocycles. At each step the difference of two representatives
at the preceding level is a coboundary, and the zero-cochain
giving it lifts term by term. Pull the torsors back to
\(U(M_{[a]}(P_v))\), using any sufficiently large \(b\).
This is possible because the structural image of \(I\) lies
in the ideal of the Taylor variables. The first vanishing
gives a section at every vertex. Now suppose a section has been
chosen at order \(a\). The reduction of any section at order
\(a+1\) differs from the chosen one by a unique element of
\(M_{[a]}(P_v)\).
Lift this element along the surjection
\(M_{[a+1]}(P_v)\to M_{[a]}(P_v)\) and subtract it. Thus we
can and do choose the sections compatibly.
Pull the two sections along an edge to \(U(M_{[a]}(E_\alpha))\).
Their difference, terminal minus initial, is a unique element
of \(M_{[a]}(E_\alpha)\) by the second vanishing. Augmentation and
passage to the limit give an element \(d_\alpha\in R\).
For \(\alpha:v\to w\), let \(P_{vw}\) be the unique path from
\(v\) to \(w\) in the chosen spanning forest. Give each edge
\(\beta\) on the path sign \(\epsilon_\beta=1\) if traversed in
its orientation and \(-1\) otherwise. Put
\[
 \Psi_\alpha(n)=d_\alpha-\sum_{\beta\in P_{vw}}\epsilon_\beta d_\beta.
\]
The sum is empty for a loop, and \(\Psi_\alpha(n)=0\) on the forest.
Changing vertex sections adds \(b_w-b_v\) to \(d_\alpha\) by
compatibility with augmentation. The path sum changes by the same
amount by telescoping, so \(\Psi_\alpha(n)\) is unchanged.
The construction is independent of the cocycles. Indeed, at
any fixed order use the same sufficiently high source index
for the two choices. A change by a coboundary changes both
pullbacks on each edge by the pullback of the same zero-cochain.
The remaining changes are vertex differences, which the
normalization removes. Addition and scalar multiplication of
cocycles and of their local primitives show that \(\Psi_\alpha\)
is \(R\)-linear.

Let \(\partial\) be a \(V\)-derivation of \(R\). By the construction
in Section~\ref{sec:taylor}, differentiating a representative at
level \(b+1\) gives a representative of \(\partial n\) at level \(b\).
On each Taylor ring use the derivation of
Lemma~\ref{lem:taylor-natural} from order \(a+1\) to order \(a\).
It commutes with the maps on edges and agrees with \(\partial\)
along the structural map from \(R\). By the quotient rule we can
differentiate the local primitives. Their derivatives are
primitives for the differentiated cocycle. On each edge their
difference is the restriction of the derivative of the global
difference. By uniqueness of extension the two agree on the
whole edge. Only now do we apply augmentation, using
\(\partial(\m^{a+1})\subseteq\m^a\). Normalization uses only
sums and differences, and we obtain
\(\Psi_\alpha(\partial n)=\partial\Psi_\alpha(n).\)
\end{proof}

\begin{proof}[Proof of Proposition~\ref{prop:detect-integral}]
We compare the forms of Lemma~\ref{lem:integral-forms} modulo \(u\)
with the rows of Lemma~\ref{lem:edge-descent}.
Suppose \(n\) has image \(\sum_i a_i g_i\). At level \(q\)
choose \(a>d(q-1)\). Since
\(\mathfrak z^a\subseteq(z_1^q,\ldots,z_d^q)\) and
\(\m^a\subseteq(x_1^q,\ldots,x_d^q)\), reduction to rectangular
truncations modulo \(u\) commutes with augmentation and, by
Lemma~\ref{lem:taylor-natural}, with the edge maps.
On \(X_q\) the reduction of the given additive torsor is
isomorphic to the sum, with coefficients \(a_i\), of the
additive torsors obtained from the \(\mathcal T_{i,q}\).
To choose these isomorphisms compatibly, fix \(q\) and consider
\[
 Y_q\longrightarrow\Gamma(X_q,\mathcal O)
 \longrightarrow\mathrm{H}^1_\m(Y_q)\longrightarrow0.
\]
Since the ring transitions are surjective, the images of later
section groups contain the image of \(Y_q\). Modulo this image
they form a descending chain of submodules of the Artinian module
\(\mathrm{H}^1_\m(Y_q)\), so they stabilize. The isomorphisms at
level \(q\) form a torsor under \(\Gamma(X_q,\mathcal O)\).
The images of later isomorphism sets are therefore nested nonempty
cosets of these subgroups and stabilize as well. The stable images
map onto one another, giving the desired compatible choices.
Put \(D_{v,q}=M_q(P_v)/uM_q(P_v)\). Modulo the nilpotent
ideal of the \(z_i\) this ring is \(P_v/uP_v\). The composite
\[
              U(P_v/uP_v)\longrightarrow U(D_{v,q})\longrightarrow X_q
\]
factors through \(X_1\). First lift our chosen section of each \(\mathcal T_i\)
on \(U(P_v/uP_v)\) to a section of the pullback of
\(\mathcal T_{i,q}\) on \(U(D_{v,q})\). Formal \'etaleness gives uniqueness
and hence compatibility as \(q\) varies.
Now extend the structure groups, multiply by the \(a_i\), add,
and transport the resulting section by the chosen isomorphism.
The differences between the reductions of our integral sections
and the transported sections are compatible functions on the
punctured spectra of \(M_q(P_v)/uM_q(P_v)\). We claim that
they come from a compatible family
\[
              b_{v,q}\in M_q(P_v)/uM_q(P_v).
\]
If \(u\notin v\), then \(u\) acts injectively on the graded
pieces of the filtration of \(M_q(P_v)\), hence on \(M_q(P_v)\).
The coefficient sequence gives vanishing in degrees zero and one
on \(D_{v,q}\), as required.
If \(u\in v\), then \(p\in v\), so \(P_v=(A/v)^+\) is a perfect
domain. In this case
\(D_{v,q}=P_v[z]/(z_1^q,\ldots,z_d^q,\varphi)\), where
\(\varphi=\gamma(b+z)\) and \(b_i\) is the image of \(x_i\) in \(A/v\).
Choose a system of parameters of \(A/v\). Its images in the
coefficient ring give a cover of \(U(D_{v,q})\) by principal opens,
since the \(z_i\) are nilpotent. Let \(\mathcal C^\bullet\) be the
augmented \v{C}ech complex on these parameters over \(P_v\), with
each term replaced by its formal power series module in \(z\).
By \eqref{eq:depth-absolute}, this complex is exact in degrees
zero, one and two, coefficient by coefficient.
Since \(\varphi\) reduces to \(\gamma(z)\ne0\) at the closed point
of \(P_v\), it is nonzero in \(T[[z]]\) for every localization
\(T\) occurring in the complex. Thus
\[
 0\longrightarrow\mathcal C^\bullet
 \xrightarrow{\varphi}\mathcal C^\bullet
 \longrightarrow\mathcal C^\bullet/\varphi\mathcal C^\bullet
 \longrightarrow0
\]
is exact, and the quotient complex is exact in degrees zero and one.
For each such \(T\), the division argument in the proof of
Lemma~\ref{lem:branch-separation} identifies \(T[[z]]/(\varphi)\) with
\(\varprojlim_q T[z]/(z_1^q,\ldots,z_d^q,\varphi)\).
Write \(\mathcal C_q^\bullet\) for the augmented \v{C}ech complex
of \(D_{v,q}\), with \(D_{v,q}\) in degree zero and differentials
\(d_q^i\). Then \(\varprojlim_q\mathcal C_q^\bullet\) identifies
termwise with \(\mathcal C^\bullet/\varphi\mathcal C^\bullet\).
Exactness in degrees zero and one and left exactness of inverse
limits give
\[
 \varprojlim_q D_{v,q}
 \xrightarrow{\ \sim\ }\ker\bigl(\varprojlim_q d_q^1\bigr)
 =\varprojlim_q\ker d_q^1
 =\varprojlim_q\Gamma(U(D_{v,q}),\mathcal O).
\]
Thus the compatible differences extend uniquely as a family.
Augmentation gives \(b_v\in\varprojlim_q C/(x_i^q)_i=C\)
by completeness and cofinality. For a branch \(\lambda:E_\alpha\to L\),
the induced map to \(L_q\) of Lemma~\ref{lem:branch-separation}
is \(1\otimes\lambda\) in the tensor presentation. To check
compatibility with augmentation, write \(\bar t\in k\) for the
residue of \(t\in E_\alpha/uE_\alpha\). On either side the composite is
\[
 r\otimes t\longmapsto r\,\bar t^{\,q}\pmod{(x_1^q,\ldots,x_d^q)},
\]
since the branch map induces the identity on \(k\).
On \(U(L_q)\) the image of the integral
difference is the sum of
\(\sum_i a_i c_{\alpha,\lambda,i}\) and the images of the
differences \(b_{w,q}-b_{v,q}\), each taken after applying the
two structural maps. In fact the differences
of the finite \'etale sections are already determined on the
reduction \(U(L)\). Both sides are compatible global functions
on the affine thickenings. By Lemma~\ref{lem:branch-separation}
they agree there, so we can apply augmentation to obtain
\[
    d_\alpha\bmod u=\sum_i a_i c_{\alpha,\lambda,i}+b_w-b_v .
\]
On the chosen branch of each forest edge the constants vanish.
Summing along \(P_{vw}\) therefore gives
\(\sum_{\beta\in P_{vw}}\epsilon_\beta d_\beta\bmod u=b_w-b_v\).
Subtracting this identity gives
\[
             \Psi_\alpha(n)\bmod u=\sum_i a_i c_{\alpha,\lambda,i}
             \quad\text{for every }(\alpha,\lambda).
\]

Choose \(r\) independent rows by Lemma~\ref{lem:edge-descent}
and let \(\Delta\) be the resulting invertible matrix.
For the corresponding forms \(\Psi_u=(\Psi_j)_j\) we have
\[
 \Psi_u(n)\bmod u=\Delta(a_i)_i.
\]
Taking \(n=0\) shows that every relation among the \(g_i\)
has zero coefficient vector. Thus \eqref{eq:coefficient} induces
an injection \(\kappa_u:N/uN\hookrightarrow C^r\) sending
\(\bar n\) to its unique coefficient vector. We obtain the
commutative diagram
\[
\begin{array}{ccccc}
 N&\multicolumn{3}{c}{\xrightarrow{\hspace{2em}\Psi_u\hspace{2em}}}&R^r\\
 \big\downarrow&&&&\big\downarrow\\
 N/uN&\xrightarrow{\ \kappa_u\ }&C^r&
 \xrightarrow{\ \Delta\ }&C^r .
\end{array}
\]
Since \(\Psi_u\bmod u=\Delta\kappa_u\), the reduction is injective.
\end{proof}

\section{Saturated submodules and the proof of Theorem~\ref{thm:main}}\label{sec:finish}

Combining the forms for all prime factors of \(p\) embeds \(N\)
in a free module with \(p\)-saturated image. We show that stability
under derivations makes this image a direct summand.

Set \(K=\operatorname{Frac}V\) and \(K_R=\operatorname{Frac}R\).
All derivations are over \(V\).

\begin{lemma}\label{lem:constants}
A nonzero ideal of \(R\) stable under all derivations contains
a power of \(p\). The common field of constants \(K_{\mathrm{c}}\) in \(K_R\)
is a finite extension of \(K\), and its valuation ring is
contained in \(R\).
\end{lemma}
\begin{proof}
For a maximal ideal of \(R[1/p]\) let \(\p\) be its contraction.
Then \(R/\p\) is a one-dimensional complete local domain
\cite[Lemma~2]{MaDepth}. Indeed, in higher dimension we could extend
\(p\) to a system of parameters and take a minimal prime over the
remaining parameters. Its inverse image would strictly contain
\(\p\) and still avoid \(p\).
Since \(p\) is a parameter, \(R/\p\) is finite over \(V\), by
lifting a basis modulo \(p\) and successive approximation.
Its normalization is a finite complete discrete valuation
ring \(V'\) over \(V\). Let \(\alpha_i\) be the images of the
\(x_i\) there. In \(V'[[x_1,\ldots,x_d]]\) use coordinates
\(Z_i=x_i-\alpha_i\). The prime \((Z_1,\ldots,Z_d)\)
contains \(f\). After inverting \(p\) the coefficient extension
is finite \'etale, so the quotient by \(f\) at this prime
is regular. In the completion before quotienting, namely
\(K_1[[Z_1,\ldots,Z_d]]\) for \(K_1=\operatorname{Frac}V'\),
the equation has a nonzero linear term. Relabel so that
\(f_{x_d}\) is a unit there. The formal implicit function
theorem identifies the completed quotient with
\(K_1[[Z_1,\ldots,Z_{d-1}]]\). The map from \(R_\p\)
to this ring is faithfully flat and local.
For \(i<d\), the derivation
\(\delta_i=f_{x_d}\partial_{x_i}-f_{x_i}\partial_{x_d}\)
annihilates \(f\) and descends to \(R\). On the completed quotient
\(f_{x_d}^{-1}\delta_i=\partial_{Z_i}\).
A nonzero stable ideal contained in \(\p\) would therefore extend
to a nonzero proper ideal stable under the coordinate derivatives.
For a nonzero series in this ideal, choose a term \(c_\alpha Z^\alpha\)
of least total degree. Its derivative of multi-index \(\alpha\)
has constant coefficient \(\alpha!c_\alpha\ne0\), a contradiction.
Thus the ideal becomes the unit ideal in \(R[1/p]\), so it
contains a power of \(p\).

Fix one such embedding into \(K_1[[Z_1,\ldots,Z_{d-1}]]\).
In the fraction field the common constants of the coordinate
derivatives form \(K_1\), as follows by embedding into an
iterated Laurent series field. Hence \(K_{\mathrm{c}}\subseteq K_1\) is
finite over \(K\). Its valuation ring lies in \(R\) by
integrality over \(V\) and normality of \(R\).
\end{proof}

\begin{lemma}\label{lem:saturated}
Let \(L_0\) be an \(R\)-submodule of \(R^b\) stable under
coordinatewise derivations. Suppose that \(L_0\cap pR^b=pL_0\). Then \(L_0\)
is a direct summand of \(R^b\). In particular \(L_0=0\)
if \(L_0\subseteq\m R^b\).
\end{lemma}
\begin{proof}
Let \(s\) be the rank of \(L_0\). We may assume \(s>0\).
Extend each derivation to \(K_R\) by the quotient rule.
The Leibniz rule shows that the subspace \(K_R\cdot L_0\) of
\(K_R^b\) is stable. After permuting the coordinates, projection
onto the first \(s\) identifies it with \(K_R^s\). Write the
inverse as \(v\mapsto(v,B_0v)\). Differentiating \((e_i,B_0e_i)\)
for a standard basis vector \(e_i\) gives a vector in the same
subspace whose first \(s\) coordinates are zero. Thus
\(\partial(B_0e_i)=0\) for all \(i\), and \(B_0\) has entries in \(K_{\mathrm{c}}\).
Let \(O_{\mathrm{c}}\) be the valuation ring of \(K_{\mathrm{c}}\). The intersection
of the graph over \(K_{\mathrm{c}}\) with \((O_{\mathrm{c}})^b\) is saturated and hence
a direct summand of rank \(s\) over the discrete valuation ring
\(O_{\mathrm{c}}\). By Lemma~\ref{lem:constants}, \(O_{\mathrm{c}}\subseteq R\).
Extending scalars gives a direct summand \(P\subseteq R^b\).
It contains \(L_0\) since \(R^b/P\) is torsionfree and
\(K_R\cdot P=K_R\cdot L_0\).
The constant basis of \(P\) makes \(P\) stable under derivations.
Set \(\mathfrak a=\operatorname{Ann}_R(P/L_0)\). Since \(P/L_0\) is finite
and torsion, \(\mathfrak a\ne0\). For \(r\in \mathfrak a\) and \(v\in P\),
\[
 \partial(r)v=\partial(rv)-r\partial(v)\in L_0.
\]
Thus \(\mathfrak a\) is stable, so \(p^a\in \mathfrak a\) for some \(a\) by
Lemma~\ref{lem:constants}. But \(P/L_0\subseteq R^b/L_0\) has no
\(p\)-torsion by saturation. Hence \(P=L_0\). If \(P\subseteq\m R^b\),
a retraction onto \(P\) gives \(P=\m P\), so \(P=0\) by Nakayama.
\end{proof}

\begin{proof}[Proof of Theorem~\ref{thm:main}]
For each prime factor \(u\) of \(p\), up to associates, take
\(\Psi_u\) from Proposition~\ref{prop:detect-integral} and set
\[
 \Psi=(\Psi_u)_u:N\longrightarrow\bigoplus_{u\mid p}R^{r_u}=R^b.
\]
Projection to the \(u\)-summand shows that \(\Psi\) is injective
modulo \(u\). Hence Lemma~\ref{lem:prime-reduction} gives
\(\ker\Psi=0\) and \(L_0\cap pR^b=pL_0\) for \(L_0=\Psi(N)\).
Fix \(n\in N\). For a given \(u\), write its image under
\eqref{eq:coefficient} as \(\sum_i a_i g_i\).
The coordinate at \(q=1\) factors through
\(\mathrm{H}^2_\m(A)=0\). Since \(g_i\) has first coordinate
\(w_i\in\mathrm{H}^2_\m(A_0)\), we obtain
\[
 0=\sum_i a_i w_i,\quad W=\sum_i Cw_i.
\]
Independence modulo \(\m W\) in Theorem~\ref{thm:fixed} yields
\(a_i\in\m C\) for all \(i\). Thus
\(\Psi_u(n)\bmod u=\Delta(a_i)_i\in(\m C)^{r_u}\).
As \(u\in\m\), this proves \(L_0\subseteq\m R^b\).
Each \(\Psi_u\) commutes with derivations, so \(L_0\) is stable.
Lemma~\ref{lem:saturated} now gives \(L_0=0\). Injectivity of
\(\Psi\) and faithfulness of Matlis duality imply \(N=M=0\).
Lemma~\ref{lem:torsion} gives vanishing in higher degrees,
and faithful flatness descends the bound to the original ring.
\end{proof}

\begin{corollary}\label{cor:coefficient}
Assume \(\depthop A\geq3\). For each nonzero nonunit \(t\in R\), the map
\[
 \mathrm{H}_I^{d-3}(R)\longrightarrow \mathrm{H}_I^{d-3}(R/tR)
\]
is onto. For every \(n\ge1\) there is \(c\ge n\) such that both
\(\mathrm{H}^2_\m(R/I^c)\to \mathrm{H}^2_\m(R/I^n)\) and, for
every nonzero nonunit \(t\),
\(\mathrm{H}^2_\m(R/I^c)\to\mathrm{H}^2_\m(R/(I^n+tR))\) are zero.
\end{corollary}
\begin{proof}[Proof of Corollary~\ref{cor:coefficient}]
The first assertion follows from the coefficient sequence because
\(\mathrm{H}_I^{d-2}(R)=0\).

For the second assertion, put \(E_n=\Ext_R^{d-2}(R/I^n,R)\).
By Theorem~\ref{thm:main},
\[
 \varinjlim_n E_n=\mathrm{H}_I^{d-2}(R)=0.
\]
Since \(E_n\) is finitely generated, a single \(c\ge n\) kills
the images of all its generators in \(E_c\). Local duality
\cite[Tag~0AAK]{Stacks} over the regular local ring \(R\) identifies the transition on local
cohomology with the Matlis dual of \(E_n\to E_c\), hence it is zero.
The same \(c\) works after composition with reduction modulo any \(t\).
\end{proof}

\begin{example}\label{ex:two-components}
We illustrate the theorem with both horizontal and vertical
components. For \(V=W(k)\) and \(a\ge2\), take
\[
 R=V[[x,y,z,s,t]]/\bigl(p-z(x^2-y^3)^a\bigr),\quad
 I=(xs-yz,xt,yt).
\]
The ring \(R\) is regular of dimension five. Indeed, the defining
relation has linear term \(p\), so the images of \(x,y,z,s,t\)
form a basis of \(\m/\m^2\); since \(\dim R=5\), the ring is
regular. The component of
multiplicity \(a\) in the special fibre has nonnormal reduction:
under \(x=\tau^3,\ y=\tau^2\), the integral element \(x/y=\tau\)
does not belong to \(k[[\tau^2,\tau^3,z,s,t]]\).

In \(R\) we have
\[
 I=(x,y)\cap(t,xs-yz).
\]
Indeed, \(xs-yz\in(x,y)\), and since \(t\) is regular modulo
\((x,y)\) we have \((x,y)\cap(t)=t(x,y)\). An element of
\((x,y)\cap(t,xs-yz)\), written \(ta+(xs-yz)b\), therefore has
\(a\in(x,y)\), and so lies in \(I\).
The first quotient is \(k[[z,s,t]]\). The second is a
three-dimensional Cohen--Macaulay domain. To see this, first
kill the parameter \(t\). In the resulting regular ring the
initial form of \(xs-yz\) is the irreducible quadric \(xs-yz\).
The associated graded ring of the quotient is therefore
\(k[x,y,z,s]/(xs-yz)\), a domain. The initial form
\(zx^{2a}\) of \(p\) is nonzero in this ring. Thus the two
components of \(R/I\) are vertical and horizontal, respectively.
Moreover \(t\) represents a nonzero element of \(R/I\) killed
by \(p\). The exact sequence
\[
 0\to R/I\to R/(x,y)\oplus R/(t,xs-yz)
       \to k[[z,s]]\to0
\]
gives \(\depthop(R/I)\ge3\) by the depth lemma
\cite[Tag~00LX]{Stacks}. Equality follows
from dimension. For \(\p=(x,y)\) we have \(\dim R_\p=2\) and
\(IR_\p=\p R_\p\), since \(t\notin\p\). Thus
\[
 \mathrm{H}^2_I(R)_\p\cong\mathrm{H}^2_{\p R_\p}(R_\p)\ne0
\]
by Grothendieck nonvanishing. Theorem~\ref{thm:main} gives the
reverse bound, so \(\cd(I,R)=2\).
\end{example}

\section*{Acknowledgments}
The authors used OpenAI's ChatGPT and Codex, to explore and check arguments, search for
references, and draft and revise the exposition.  The authors take responsibility for the mathematics
and the exposition.

\section*{Funding}
This research was partially supported by the National Natural
Science Foundation of China (12571035, 12671053).

\section*{Competing interests}
The authors declare no competing interests.

\medskip
\noindent School of Mathematical Sciences, Sichuan Normal University,
Chengdu 610068, P.R. China\par
\noindent\textit{e-mail:} \href{mailto:ggcdai@163.com}{ggcdai@163.com}\par
\medskip
\noindent School of Science, Zhejiang University of Science and Technology,
Hangzhou 310023, P.R. China\par
\noindent\textit{e-mail:} \href{mailto:yangxy@zust.edu.cn}{yangxy@zust.edu.cn}\par
\end{document}